\pdfoutput=1
\documentclass[11pt]{article}
\usepackage{techreport}

\usepackage{amsmath,amssymb,amsthm,mathtools,bm}
\usepackage{booktabs,tabularx,array}
\usepackage{graphicx}
\usepackage{enumitem}
\usepackage{xcolor}
\usepackage{microtype}
\usepackage[colorlinks=true,allcolors=TRaccent]{hyperref}
\usepackage{url}
\usepackage[noabbrev]{cleveref}

\allowdisplaybreaks
\setlist[itemize]{leftmargin=1.6em,itemsep=0.25em,topsep=0.35em}
\setlist[enumerate]{leftmargin=1.8em,itemsep=0.25em,topsep=0.35em}

\newtheorem{theorem}{Theorem}[section]
\newtheorem{proposition}[theorem]{Proposition}
\newtheorem{lemma}[theorem]{Lemma}
\newtheorem{corollary}[theorem]{Corollary}
\theoremstyle{definition}
\newtheorem{definition}[theorem]{Definition}
\theoremstyle{remark}
\newtheorem{remark}[theorem]{Remark}

\crefname{theorem}{Theorem}{Theorems}
\Crefname{theorem}{Theorem}{Theorems}
\crefname{proposition}{Proposition}{Propositions}
\Crefname{proposition}{Proposition}{Propositions}
\crefname{lemma}{Lemma}{Lemmas}
\Crefname{lemma}{Lemma}{Lemmas}
\crefname{corollary}{Corollary}{Corollaries}
\Crefname{corollary}{Corollary}{Corollaries}
\crefname{definition}{Definition}{Definitions}
\Crefname{definition}{Definition}{Definitions}
\crefname{remark}{Remark}{Remarks}
\Crefname{remark}{Remark}{Remarks}
\crefname{section}{Section}{Sections}
\Crefname{section}{Section}{Sections}
\crefname{appendix}{Appendix}{Appendices}
\Crefname{appendix}{Appendix}{Appendices}

\newcommand{\R}{\mathbb{R}}
\newcommand{\E}{\mathbb{E}}
\newcommand{\Pp}{\mathbb{P}}
\newcommand{\one}{\bm{1}}
\newcommand{\diag}{\operatorname{diag}}

\newcommand{\NS}{\mathrm{NS}}
\newcommand{\cC}{\mathcal{C}}
\newcommand{\cQ}{\mathcal{Q}}
\newcommand{\cN}{\mathcal{N}}
\newcommand{\norm}[1]{\left\lVert #1\right\rVert}

\title{Restricted Eigenvalues and Max-Norm Bounds for Normal-Score Correlation Matrices}

\author{Tuo Zhao}
\affiliation{Georgia Tech}

\begin{document}

\maketitle

\begin{abstract}
In a $p$-dimensional Gaussian copula model, the latent correlation matrix $\Sigma$
determines the dependence structure, while the marginal distributions are unspecified. The
normal-score, or van der Waerden, correlation matrix $\widehat\Sigma^{\NS}$ is the sample
correlation matrix computed after the ranks of $n$ independent observations are replaced by
normal quantiles. In fixed dimension it is asymptotically efficient. In high dimension, a
previous analysis gives an entrywise expansion, but its remainder bound constrains $p$
relative to $n$. We compare $\widehat\Sigma^{\NS}$ with an oracle, the sample correlation
matrix $\widehat R^G$ of the latent Gaussian data, and prove that
$\|\widehat\Sigma^{\NS}-\widehat R^G\|_{\max}\lesssim(\log p+\log\log n)/n$ with high
probability. This bound is tight in $n$: its $\log\log n$ term cannot be removed. When
$\log p=o(n)$, the distance to the oracle is negligible relative to the usual rate
$\sqrt{\log p/n}$, so the oracle's entrywise and restricted-eigenvalue guarantees carry over
to $\widehat\Sigma^{\NS}$. In particular, for sparsity level $s$, the restricted eigenvalues
of $\widehat\Sigma^{\NS}$ are bounded away from zero whenever those of $\Sigma$ are, once
$n\gtrsim s\log p$, the Gaussian-design sample-size order. Moreover,
$\|\widehat\Sigma^{\NS}-\Sigma\|_{\max}\lesssim\sqrt{\log p/n}$ with no restriction on $p$
relative to $n$, and when $\log p=o(n)$ this rate is sharp. For sparse targets of any
$\ell_1$ norm, normal-score procedures for Gaussian copula regression and inverse
correlation estimation therefore attain the usual $\sqrt{s\log p/n}$ rate at Gaussian-design
sample sizes. This rests on comparing loss gradients with the oracle's, an argument that may
be of independent interest. The proof of the oracle bound couples each normalized score
column with the latent Gaussian column. Their distance, a one-dimensional matching error, is
a Lipschitz function of the latent column with mean square of order $\log\log n$, so
Gaussian concentration controls all columns at once.
\end{abstract}

\contentspage

\section{Introduction}
\label{sec:intro}

Let $X=(X_1,\ldots,X_p)^\top$ follow a $p$-dimensional Gaussian copula model, also known as
the nonparanormal model \citep{LiuLaffertyWasserman2009}: there are unknown strictly
increasing marginal transformations $f_1,\ldots,f_p$ such that
\begin{equation}
Z=f(X):=(f_1(X_1),\ldots,f_p(X_p))^\top\sim N_p(0,\Sigma),
\qquad \diag(\Sigma)=\one .
\label{eq:model}
\end{equation}
The correlation matrix $\Sigma$ of the latent vector $Z$ determines the dependence
structure; the marginal distributions are unspecified. Since $Z_j\sim N(0,1)$, we have
$f_j=\Phi^{-1}\circ F_j$, where $F_j$ and $\Phi$ are the distribution functions of $X_j$ and
$Z_j$. Our goal is to estimate $\Sigma$ from $n$ iid observations of $X$.

The transformations are unknown but preserve ranks, so $\Sigma$ can be estimated from the
ranks of the observations. Two families of rank-based estimators are in use. The first is
based on Kendall's tau and Spearman's rho: in the Gaussian copula model, $\Sigma_{jk}$ is a
sine transform of either coefficient, so the sample coefficients yield estimates of
$\Sigma_{jk}$ \citep{LiuHanYuanLaffertyWasserman2012}. The high-dimensional theory of these
estimators is well developed. \Citet{LiuHanYuanLaffertyWasserman2012} bound their errors
entrywise. Later work bounds them in spectral norm over sparse submatrices:
\citet{MitraZhang2014} for both coefficients in this model, and \citet{BarberKolar2018} for
Kendall's tau in the more general transelliptical model.

Such estimates of $\Sigma$ are the input for sparse estimation. The sparse coefficients of a
Gaussian copula regression and the sparse inverse correlation matrix of a Gaussian copula
graphical model can both be estimated by $\ell_1$-penalized quadratic programs of Lasso
type. Their Hessian is the estimate of $\Sigma$ or a block of it. The sine-transformed
estimates, however, can be indefinite, and then the quadratic program need not be convex; a
projection onto the positive semidefinite matrices may be required
\citep{LiuHanYuanLaffertyWasserman2012,ZhaoRoederLiu2012,XueZou2012,CaiZhang2018,ZhaoGenest2019}.

The second family, the subject of this paper, replaces the ranks by normal quantiles. Let
$R_{ij}$ be the rank of $X_{ij}$ among $X_{1j},\ldots,X_{nj}$, and define the scores and
their mean square by
\begin{equation}
q_r=\Phi^{-1}\!\left(\frac{r}{n+1}\right),\quad r=1,\ldots,n,
\qquad
\gamma_n=\frac1n\sum_{r=1}^n q_r^2 .
\label{eq:scores}
\end{equation}
The normal-score rank correlation estimator, or van der Waerden correlation matrix
\citep{ZhaoGenest2019}, is the normalized Gram matrix of the scores:
\begin{equation}
\widehat Z_{ij}=q_{R_{ij}},
\qquad
\widehat\Sigma^{\NS}=\frac{1}{n\gamma_n}\widehat Z^\top\widehat Z .
\label{eq:NS-def}
\end{equation}
The factor $\gamma_n$ gives it unit diagonal, and as a Gram matrix it is positive
semidefinite, so the programs above are convex without projection. For fixed dimension and
positive definite $\Sigma$, it is asymptotically semiparametrically efficient in model
\eqref{eq:model} \citep{KlaassenWellner1997,SegersVanDenAkkerWerker2014}.

In high dimension, however, the theory of normal scores is less complete, for two reasons. The Gaussian
quantile function is unbounded, so the extreme scores grow with $n$; and every rank uses the
whole column, so the scores in a column are dependent. Kendall's tau and Spearman's rho, in
contrast, are built from U-statistics with bounded kernels \citep{MitraZhang2014}, so the
arguments for them do not transfer. Early work avoided the extreme scores by Winsorization
\citep{LiuLaffertyWasserman2009}. For the untruncated estimator \eqref{eq:NS-def},
\citet[Theorem~F.1]{ZhaoGenest2019} prove a uniform asymptotic linear expansion when
$\log p=o(n)$ and $p$ is at least of order $\log n$. Their remainder bound is of
order $(\log p/n)\{\log^2n+(\log p)^{1/2}\}$. This is negligible relative to the leading
term, usually of order $\sqrt{\log p/n}$, only when $\log p=o(\sqrt n)$, and once
$\log p\gtrsim n^{2/3}$ it does not even tend to zero.

The usual analysis of the Lasso-type programs above uses two properties of the Hessian. A
bound on its entrywise error controls the gradient of the loss at the target, and a lower
bound on its restricted eigenvalues gives the loss curvature on sparse cones. An entrywise
bound also yields one for restricted eigenvalues, but the error is multiplied by a factor of
order $s$, the sparsity level. Indeed, for every $v$,
$|v^\top(\widehat\Sigma^{\NS}-\Sigma)v| \le\norm{\widehat\Sigma^{\NS}-\Sigma}_{\max}\norm{v}_1^2$,
and on an $s$-sparse cone $\norm{v}_1^2$ is at most of order $s\norm{v}_2^2$
\citep{BickelRitovTsybakov2009}. With an entrywise error of order $\sqrt{\log p/n}$, this
argument requires $n$ of order $s^2\log p$, for a fixed cone constant and population
restricted eigenvalues bounded away from zero.

Our main result, \cref{cor:oracle}, compares $\widehat\Sigma^{\NS}$ not with $\Sigma$ but
with an oracle: the Pearson correlation matrix $\widehat R^G$ of the latent Gaussian sample,
which we could compute if we knew the marginal distributions. We show that, with high
probability,
\[
\norm{\widehat\Sigma^{\NS}-\widehat R^G}_{\max}
\ \lesssim\
\frac{\log p+\log\log n}{n} .
\]
This bound is tight in $n$: for two coordinates with correlation $0<|\rho|<1$, the
corresponding entry of $\widehat\Sigma^{\NS}-\widehat R^G$ is asymptotically
$-\rho\log\log n/n$ (\cref{prop:loglog}). When $\log p=o(n)$, the bound is negligible
relative to the usual entrywise rate $\sqrt{\log p/n}$; its first term, $\log p/n$, is the
square of that rate. Applied to this smaller error, the same argument transfers restricted
eigenvalues from the oracle to $\widehat\Sigma^{\NS}$ at a sample size of order $s\log p$.
With the remainder bound of \citet{ZhaoGenest2019} in place of ours, the argument gives the sufficient
condition $n\gtrsim s\log p\{\log^2n+(\log p)^{1/2}\}$ (\cref{rem:ZG-comparison}).

Together with deviation bounds for the oracle, \cref{cor:oracle} has two consequences. The
first compares the design norms $\sqrt{v^\top\widehat\Sigma^{\NS}v}$ and
$\sqrt{v^\top\Sigma v}$ uniformly over all $v$ (\cref{thm:NS-RSC}): with high probability,
\[
\left|\sqrt{v^\top\widehat\Sigma^{\NS}v}-\sqrt{v^\top\Sigma v}\right|
\ \lesssim\
\sqrt{\frac{\log p+\log\log n}{n}}\;\norm{v}_1 .
\]
On an $s$-sparse cone, the restricted eigenvalues of $\widehat\Sigma^{\NS}$ and $\Sigma$
therefore differ by at most a constant multiple of $\sqrt{s(\log p+\log\log n)/n}$. When
those of $\Sigma$ are at least $\kappa_0>0$, the two agree up to a constant factor as close
to one as desired once $n\gtrsim s\log p$ (\cref{cor:NS-RE}), the sample-size order of
Gaussian designs \citep{RaskuttiWainwrightYu2010}. The constant in this condition absorbs
the $\log\log n$ term; it depends only on $\kappa_0$, the cone constant and the prescribed
relative accuracy.

The second consequence, \cref{thm:maxnorm}, is the max-norm bound
\begin{equation}
\norm{\widehat\Sigma^{\NS}-\Sigma}_{\max}
\ \lesssim\ \sqrt{\frac{\log p}{n}}
\label{eq:intro-max}
\end{equation}
with high probability and with no restriction on $p$ relative to $n$. It combines
\cref{cor:oracle} with the oracle's bound of the same order, which dominates the
$\log\log n$ term. The rate in \eqref{eq:intro-max} is sharp over the class of correlation
matrices: when $\Sigma=I_p$ and $n,p\to\infty$ with $\log p=o(n)$,
$\sqrt{n/\log p}\,\norm{\widehat\Sigma^{\NS}-\Sigma}_{\max}\to2$ in probability
(\cref{prop:maxnorm-lower}).

All results rest on one idea. Instead of linearizing the rank transform entry by entry, we
view the matrix of normalized scores as a perturbation of the latent Gaussian data matrix.
Each score column is a rearrangement of one fixed grid of normalized Gaussian quantiles, and
among all rearrangements it is the closest to the latent column. The difference between the
two columns, the column error, is therefore a one-dimensional matching error. Its Euclidean
norm is a distance to a fixed set, hence $1$-Lipschitz in the latent column, and its mean
square is of order $\log\log n$, a vanishing fraction of the squared column norm $n$.
Gaussian concentration therefore controls all $p$ column-error norms at once.

To pass from the columns to $\widehat\Sigma^{\NS}$, we expand $\widehat\Sigma^{\NS}-\Sigma$
into a leading term and a remainder of order $(\log p+\log\log n)/n$ in max norm
(\cref{sec:max-proof}). The column errors enter through a quadratic term, which belongs to
the remainder, and through a cross term with the latent data, which contributes to both.
Because every score column has the same norm, the part of the cross term explained by the
corresponding latent column joins the leading term to first order. Given that column, the
rest has mean zero, and it belongs to the remainder. The oracle has the same leading term
and a smaller remainder, so the leading terms cancel in the difference, which gives
\cref{cor:oracle}.

These results apply to the Lasso-type programs above, for Gaussian copula regression and
sparse inverse correlation estimation, with the normal-score matrix as Hessian. When
$n\gtrsim s\log p$ and the restricted eigenvalues of $\Sigma$ are bounded away from zero,
both attain the usual $\sqrt{s\log p/n}$ rate for targets of any $\ell_1$ norm
(\cref{sec:applications}). A gradient bound through the max-norm error would grow with this
norm, so the proofs use \cref{cor:oracle} to compare the gradient with the oracle's
(\cref{sec:gradient}).

\paragraph{Roadmap.}
\Cref{sec:main} states the main results, and \cref{sec:proofs} proves them:
\cref{sec:coupling} constructs the coupling, \cref{sec:max-proof} proves
\cref{cor:oracle,prop:loglog}, and \cref{sec:re-proof,sec:maxnorm-cor-proof} derive the
corollaries from the theorem and two deviation bounds for the oracle. The remaining proofs
are in \cref{app:grid,app:max,app:re}. \Cref{sec:applications} gives the applications, with
proofs in \cref{app:apps}, and \cref{sec:discussion} discusses the approach. The simulations in
\cref{app:sims} illustrate \cref{cor:oracle,cor:regression}.

\paragraph{Notation.}
Throughout, $n$ is the sample size, $p$ the dimension and $s$ the sparsity
level, and $[p]=\{1,\ldots,p\}$.  Tail bounds are stated as holding with probability at least $1-Ce^{-t}$ for a
tail parameter $t\ge0$, where $c,C$ denote positive universal constants whose
value may change between statements but never depends on $n,p,s,t$ or
$\Sigma$.  As usual, $a\lesssim b$ means $a\le Cb$,
$a\gtrsim b$ means $b\lesssim a$, and $a\asymp b$ means both.  For a matrix
$H$, $\norm{H}_{\max}=\max_{j,k}|H_{jk}|$, $\diag(H)$ is the vector of its
diagonal entries, and $\operatorname{Diag}(a_1,\ldots,a_p)$ is the diagonal
matrix with the indicated entries.  The vector $\one$ has all entries equal to
one, $e_j$ is the $j$th standard basis vector, and $\norm{v}_0$ is the number of nonzero coordinates of $v$.

\section{Main results}
\label{sec:main}

Since the marginal transformations in \eqref{eq:model} are strictly increasing,
the observed and latent samples have identical within-coordinate ranks.  The estimator $\widehat\Sigma^{\NS}$ is therefore a function of the latent sample $Z_1,\ldots,Z_n$, and we can compare it with the sample correlation matrix of that sample.  \Cref{sec:oracle} bounds the max-norm distance between the two matrices and shows that the
$\log\log n$ term in this bound cannot be removed.  \Cref{sec:re,sec:maxnorm}
give the restricted-eigenvalue comparisons and the sharp max-norm rate, respectively.  Throughout, $X_1,\ldots,X_n$ are iid from the continuous Gaussian copula model
\eqref{eq:model}, with $n\ge3$ and $p\ge2$ so that $\log\log n$ and $\log p$ are positive.

\subsection{Oracle approximation}
\label{sec:oracle}

Write $Z$ and $X$ also for the $n\times p$ data matrices with rows
$Z_i^\top$ and $X_i^\top$, respectively; $Z_{\cdot j}$ and $X_{\cdot j}$
denote their $j$th columns.  The oracle is the sample correlation matrix that
one would compute if the latent Gaussian data were observed.  With
$P_n=I_n-n^{-1}\one\one^\top$, the centered sample covariance matrix of these
data is $\widehat\Sigma^{G}=n^{-1}Z^\top P_nZ$, and the oracle $\widehat R^G$
has entries
$\widehat R^G_{jk}=\widehat\Sigma^{G}_{jk}/(\widehat\Sigma^{G}_{jj}\widehat\Sigma^{G}_{kk})^{1/2}$.

\begin{theorem}[Second-order oracle approximation]
\label[theorem]{cor:oracle}
For any $t\ge0$, with probability at least $1-Ce^{-t}$,
\[
\norm{\widehat\Sigma^{\NS}-\widehat R^G}_{\max}
\le
C\frac{\log p+t+\log\log n}{n}.
\]
\end{theorem}

When $\log p+t=o(n)$, the right side is negligible relative to the
usual max-norm rate $\sqrt{(\log p+t)/n}$ for $\Sigma$.  The two
matrices therefore share the leading term of their expansions around $\Sigma$
(\cref{sec:max-proof}).  For positive definite $\Sigma$, this term is the
average of the efficient influence functions, in line with the
fixed-dimension efficiency of $\widehat\Sigma^{\NS}$.  The $\log\log n$ term
is the cost of the coupling (\cref{sec:coupling}).

\begin{proposition}[The $\log\log n$ term is necessary]
\label[proposition]{prop:loglog}
Let $j\ne k$ with $|\Sigma_{jk}|<1$.  Then
$n(\widehat\Sigma^{\NS}_{jk}-\widehat R^G_{jk})/\log\log n\to-\Sigma_{jk}$ in
$L^1$ as $n\to\infty$.
\end{proposition}

Asymptotically, the normal-score correlation is on average closer to zero than
the oracle correlation, by $|\Sigma_{jk}|\log\log n/n$.  If
$\Sigma_{jk}\ne0$, the dependence of \cref{cor:oracle} on $n$ is therefore
tight: already for $p=2$, no bound of the form $C(\log p+t)/n$ holds for all
$n$ with probability at least $1-Ce^{-t}$.

\Cref{cor:oracle} lets us derive restricted-eigenvalue and max-norm guarantees
for $\widehat\Sigma^{\NS}$ from Gaussian-design bounds for the oracle.
\Cref{sec:proofs} proves \cref{cor:oracle}, \cref{prop:loglog} and the
corollaries.

\subsection{Restricted eigenvalues}
\label{sec:re}

The usual Lasso analysis needs curvature only along vectors whose $\ell_1$ norm is
concentrated on a few coordinates.  For $S\subset[p]$ and $v\in\R^p$, let
$v_S$ be $v$ with coordinates in $S^c=[p]\setminus S$ set to zero.

\begin{definition}[Cone and restricted eigenvalues]
\label[definition]{def:RE}
For $S\subset[p]$ and $c_0\ge1$, let
\[
\cC(S,c_0)=\left\{v\in\R^p:\norm{v_{S^c}}_1\le c_0\norm{v_S}_1\right\},
\]
and for a symmetric positive semidefinite matrix $H$ define
\[
\kappa_H(s,c_0)
=
\min_{1\le|S|\le s}
\inf_{v\in\cC(S,c_0)\setminus\{0\}}
\frac{\sqrt{v^\top Hv}}{\norm{v}_2}.
\]
\end{definition}

This is the normalization of \citet{RaskuttiWainwrightYu2010};
\citet{CaiZhang2018} use the squared constant.

\begin{corollary}[Two-sided comparison of the normal-score and population quadratic
forms]
\label[corollary]{thm:NS-RSC}
For any $t\ge0$, with probability at least $1-Ce^{-t}$, we have
\begin{equation}
\left|
\sqrt{v^\top\widehat\Sigma^{\NS}v}-\sqrt{v^\top\Sigma v}
\right|
\le
C\sqrt{\frac{\log p+t+\log\log n}{n}}\;\norm{v}_1
\qquad\text{simultaneously for all }v\in\R^p .
\label{eq:NS-RSC-tail}
\end{equation}
On the same event, for any $\eta\in(0,1)$ and all $v\in\R^p$,
\begin{equation}
\left|v^\top\widehat\Sigma^{\NS}v-v^\top\Sigma v\right|
\le
\eta\,v^\top\Sigma v
+\frac{2C^2}{\eta}\,\frac{\log p+t+\log\log n}{n}\norm{v}_1^2 .
\label{eq:NS-RSC}
\end{equation}
\end{corollary}

\Cref{thm:NS-RSC} states that for any direction $v$ the normal-score design
norm $\sqrt{v^\top\widehat\Sigma^{\NS}v}$ agrees with $\sqrt{v^\top\Sigma v}$ up to a
multiple of $\norm{v}_1\sqrt{(\log p+t+\log\log n)/n}$.  For the latent
Gaussian design itself, the same comparison holds without the $\log\log n$ term.
On the cone $\cC(S,c_0)$ with $|S|\le s$, $\norm{v}_1$ is at most
$(1+c_0)\sqrt s\,\norm{v}_2$, so the comparison carries over to restricted
eigenvalues.

\begin{corollary}[Restricted-eigenvalue approximation]
\label[corollary]{cor:NS-RE}
On the event of \eqref{eq:NS-RSC-tail}, for any $1\le s\le p$ and~$c_0\ge1$,
\begin{equation}
\left|
\kappa_{\widehat\Sigma^{\NS}}(s,c_0)-\kappa_\Sigma(s,c_0)
\right|
\le
C(1+c_0)\sqrt{\frac{s(\log p+t+\log\log n)}{n}} .
\label{eq:RE-transfer}
\end{equation}
Consequently, for any $\kappa_0>0$, $c_0\ge1$ and $\eta\in(0,1)$ there is a
constant $A$ depending only on $\kappa_0$, $c_0$ and $\eta$ such that
\begin{equation}
\kappa_\Sigma(s,c_0)\ge\kappa_0,
\qquad
n\ge A\,s\log p
\label{eq:slogp}
\end{equation}
imply that, with probability at least $1-C/p$,
$(1-\eta)\,\kappa_\Sigma(s,c_0)\le\kappa_{\widehat\Sigma^{\NS}}(s,c_0)\le(1+\eta)\,\kappa_\Sigma(s,c_0)$.
\end{corollary}

Thus, at the Gaussian-design sample-size order $s\log p$, $\widehat\Sigma^{\NS}$
satisfies a restricted-eigenvalue condition whenever $\Sigma$ does, so the standard
restricted-eigenvalue analysis of $\ell_1$ programs applies (\cref{sec:applications}).

\Cref{cor:oracle} alone also bounds the change in squared restricted eigenvalues
from the oracle to $\widehat\Sigma^{\NS}$.

\begin{corollary}[Oracle restricted eigenvalues]
\label[corollary]{cor:oracle-RE}
For any $t\ge0$, with probability at least $1-Ce^{-t}$, we have, for all
$1\le s\le p$ and $c_0\ge1$,
\[
\bigl|\kappa_{\widehat\Sigma^{\NS}}(s,c_0)^2-\kappa_{\widehat R^G}(s,c_0)^2\bigr|
\le
C(1+c_0)^2\,s\,\frac{\log p+t+\log\log n}{n} .
\]
\end{corollary}

The comparison with $\Sigma$ in \eqref{eq:NS-RSC-tail} also controls quadratic forms over sparse vectors.  For $S\subset[p]$, let $\Sigma_{SS}$ be the principal submatrix of $\Sigma$ with rows and columns in $S$.

\begin{corollary}[Two-sided sparse control]
\label[corollary]{cor:sparse-op}
On the event of \eqref{eq:NS-RSC-tail},
\[
\sup_{\norm{v}_2=1,\ \norm{v}_0\le s}
\left|v^\top(\widehat\Sigma^{\NS}-\Sigma)v\right|
\le
2\sqrt{\Lambda_s}\,r\sqrt s+r^2s ,
\]
where $r=C\sqrt{(\log p+t+\log\log n)/n}$ and
$\Lambda_s=\max_{|S|\le s}\lambda_{\max}(\Sigma_{SS})$.
\end{corollary}

When $\Lambda_s$ is bounded, $t\lesssim\log p$ and $s(\log p+\log\log n)\lesssim n$, this bound
is of order $\sqrt{s(\log p+\log\log n)/n}$, whereas the latent Gaussian
sample covariance has a bound of order $\sqrt{s\log(ep/s)/n}$
\citep[eq.~(1.2)]{MitraZhang2014}.  The two orders agree whenever
$\log p+\log\log n\lesssim\log(ep/s)$, for example when $s\le\sqrt p$ and
$\log\log n\lesssim\log p$.

\subsection{Max-norm rate}
\label{sec:maxnorm}

\begin{corollary}[Max-norm rate]
\label[corollary]{thm:maxnorm}
For any $t\ge0$, with probability at least $1-Ce^{-t}$, we have
\begin{equation}
\norm{\widehat\Sigma^{\NS}-\Sigma}_{\max}
\le
C\left\{
\sqrt{\frac{\log p+t}{n}}
+\frac{\log p+t+\log\log n}{n}
\right\}.
\label{eq:max-refined}
\end{equation}
\end{corollary}

On the same event, the second term can be dropped (see \cref{sec:maxnorm-cor-proof}):
\begin{equation}
\norm{\widehat\Sigma^{\NS}-\Sigma}_{\max}
\le
C\sqrt{\frac{\log p+t}{n}} .
\label{eq:max-sharp}
\end{equation}
The bound is informative as long as $\log p+t\le cn$, so $p$ may be exponential in $n$.

\begin{proposition}[Sharpness of the max-norm rate]
\label[proposition]{prop:maxnorm-lower}
Suppose that $\Sigma=I_p$ and $n,p\to\infty$ with $\log p=o(n)$.  Then
\[
\sqrt{\frac{n}{\log p}}\;\norm{\widehat\Sigma^{\NS}-I_p}_{\max}
\longrightarrow2
\qquad\text{in probability}.
\]
In particular the order in \eqref{eq:max-sharp} is exact for $t\lesssim\log p$.
\end{proposition}

\Citet{CaiJiang2012} prove the limit in \cref{prop:maxnorm-lower} for
$\widehat R^G$; \cref{app:re} transfers it to $\widehat\Sigma^{\NS}$.

For restricted eigenvalues, the sharp max-norm rate $\sqrt{\log p/n}$ is not
enough at sample sizes of order $s\log p$.  The generic inequality
$|v^\top(\widehat\Sigma^{\NS}-\Sigma)v|
\le\norm{\widehat\Sigma^{\NS}-\Sigma}_{\max}\norm{v}_1^2$ then transfers restricted eigenvalues from
$\Sigma$ to $\widehat\Sigma^{\NS}$ only for
$n\gtrsim s^2\log p/\kappa_\Sigma^4$.  But the distance to
the oracle is at most of order $(\log p+\log\log n)/n$
(\cref{cor:oracle}).  When $\kappa_\Sigma$ is bounded away from
zero, the same inequality therefore transfers restricted
eigenvalues from $\widehat R^G$ to
$\widehat\Sigma^{\NS}$ at the order $s\log p$ (\cref{cor:oracle-RE}).

\section{Proofs of the main results}
\label{sec:proofs}

We couple each score column with its latent column (\cref{sec:coupling}) and expand
$\widehat\Sigma^{\NS}$ and $\widehat R^G$ around $\Sigma$ to prove \cref{cor:oracle,prop:loglog}
(\cref{sec:max-proof}).  The corollaries then need only deviation bounds for the oracle (\cref{sec:re-proof,sec:maxnorm-cor-proof}).  Other proofs are in
\cref{app:grid,app:max,app:re}.  For each $t$, any fixed number of the events below hold jointly with probability
at least $1-Ce^{-t}$, after increasing $C$.

\subsection{Normal-score coupling}
\label{sec:coupling}

Normal scoring keeps the order within each column and replaces the observed
values by a fixed grid of normalized Gaussian quantiles.  The latent observations
have the same order, and their ordered values fluctuate around these
quantiles, so the score column should be close to the latent one.  No rearrangement of this grid is closer, so the Euclidean norm of a column's error is the distance from the latent column to
the fixed set of these rearrangements, hence $1$-Lipschitz in that column.  A one-dimensional quantile comparison gives the order of its mean
square, and Gaussian concentration with a union bound over columns then gives the
uniform bound below (\cref{app:grid}).

Define the normalized score matrix and the coupling error by
\[
\widetilde Z=\gamma_n^{-1/2}\widehat Z,
\qquad
E=\widetilde Z-Z,
\]
so that $\widehat\Sigma^{\NS}=n^{-1}\widetilde Z^\top\widetilde Z$ by \eqref{eq:NS-def} and
$\widetilde Z=Z+E$.  For $z\in\R^n$ with distinct
coordinates, let $\cN_n(z)$ assign $q_r/\sqrt{\gamma_n}$ to the coordinate of
rank $r$.  Since $X_{\cdot j}$ and $Z_{\cdot j}$ have the same ranks,
$\widetilde Z_{\cdot j}=\cN_n(Z_{\cdot j})$ almost surely.  \Cref{sec:max-proof} uses two
consequences of the construction: the coupling error
$E_{\cdot j}=\cN_n(Z_{\cdot j})-Z_{\cdot j}$ is a function of $Z_{\cdot j}$
alone, and every column of $\widetilde Z$ has squared norm
$\gamma_n^{-1}\sum_rq_r^2=n$.

\begin{lemma}[Columnwise coupling error]
\label[lemma]{lem:uniform-column}
For every $j\in[p]$, we have $\E\norm{E_{\cdot j}}_2^2\le C\log\log n$, and $\E\norm{E_{\cdot j}}_2^2/\log\log n\to1$ as $n\to\infty$.
For any $t\ge0$, with probability at least $1-e^{-t}$, we~have
\begin{equation}
\max_{j\le p}\norm{E_{\cdot j}}_2
\le
C\{\sqrt{\log\log n}+\sqrt{\log p+t}\}.
\label{eq:uniform-column}
\end{equation}
\end{lemma}

\Cref{cor:oracle} needs the uniform bound, and \cref{prop:loglog} needs the
limit.  The mean-square bound rests on a result of
\citet{BobkovLedoux2019} on Gaussian empirical measures, and the limit rests on a result of
\citet{BerthetFort2020}.  In both cases we also compare the score grid with
$N(0,1)$.

\subsection{Proofs of Theorem~\ref{cor:oracle} and Proposition~\ref{prop:loglog}}
\label{sec:max-proof}

We expand both matrices around $\Sigma$ to first order.  The two expansions
have the same leading term, so only their remainders are left in the
difference.  The coupling controls the remainder of the normal-score expansion,
and Gaussian moment bounds control that of the oracle.  With
$\widetilde Z=Z+E$ as in \cref{sec:coupling},
define $\widehat\Sigma^{G}_0=n^{-1}Z^\top Z$, $A=n^{-1}Z^\top E$ and
$B=n^{-1}E^\top E$, so that $\widehat\Sigma^{\NS}=\widehat\Sigma^{G}_0+A+A^\top+B$.  Here $A$ is
the cross term between the latent design and the coupling error, and $B$ is
quadratic in the coupling error.

Both expansions have leading term $n^{-1}\sum_{i=1}^n\Psi_\Sigma(Z_i)$,
where for $z\in\R^p$
\begin{equation}
\Psi_\Sigma(z)
=
zz^\top-\frac12\left\{
\operatorname{Diag}(z_1^2,\ldots,z_p^2)\Sigma
+\Sigma\operatorname{Diag}(z_1^2,\ldots,z_p^2)
\right\},
\label{eq:Psi}
\end{equation}
with $(j,k)$ entry
$\psi_{jk}(z)=z_jz_k-\tfrac12\Sigma_{jk}(z_j^2+z_k^2)$.  The matrix
$\Psi_\Sigma(z)$ is the first-order effect of one latent observation $z$ on a
correlation matrix: $zz^\top-\Sigma$, corrected for the normalization of
the diagonal.  Its
diagonal entries vanish and its mean under $N_p(0,\Sigma)$ is zero.  For
positive definite $\Sigma$, $\psi_{jk}$ is the efficient influence
function for $\Sigma_{jk}$ in the Gaussian copula model
\citep{KlaassenWellner1997,SegersVanDenAkkerWerker2014}; the definition and the
max-norm bounds below apply to all correlation matrices $\Sigma$.

The cross term $A$ contributes to both the leading term and the remainder.  To
separate these contributions, we first use the Gaussian regression of $Z_{\cdot k}$ on
$Z_{\cdot j}$.  It splits
$A_{kj}$ into $\Sigma_{kj}A_{jj}$ and a residual, which is centered Gaussian
given $Z_{\cdot j}$ because $E_{\cdot j}$ depends only on $Z_{\cdot j}$.  The
diagonal entries $A_{jj}$ follow from the fixed score-column norms: expanding
$n=\norm{Z_{\cdot j}+E_{\cdot j}}_2^2$ gives
$A_{jj}=-\tfrac12(\Delta_0)_{jj}-\tfrac12(\Delta_B)_{jj}$, where $\Delta_0$ and
$\Delta_B$ are the diagonal matrices with entries
$(\widehat\Sigma^{G}_0)_{jj}-1$ and $B_{jj}$.  In $A+A^\top$, the part from
$\Delta_0$ combines with $\widehat\Sigma^G_0-\Sigma$ to give
$n^{-1}\sum_i\Psi_\Sigma(Z_i)$; the part from $\Delta_B$ is quadratic in $E$ and,
like the residuals, belongs to the remainder.

\begin{proposition}[Conditional decomposition of the cross term]
\label[proposition]{prop:decomposition}
For $j,k\in[p]$, define
$\Xi_{kj}=n^{-1}(Z_{\cdot k}-\Sigma_{kj}Z_{\cdot j})^\top E_{\cdot j}$.
Then $\Xi_{jj}=0$ and
\begin{equation}
\widehat\Sigma^{\NS}-\Sigma
=
\frac1n\sum_{i=1}^n\Psi_\Sigma(Z_i)+R_n,
\qquad
R_n
=
\Xi+\Xi^\top+B
-\frac12(\Delta_B\Sigma+\Sigma\Delta_B).
\label{eq:R}
\end{equation}
Moreover, conditionally on $Z_{\cdot j}$,
\begin{equation}
\Xi_{kj}\mid Z_{\cdot j}
\sim
N\!\left(
0,\frac{1-\Sigma_{jk}^2}{n^2}\norm{E_{\cdot j}}_2^2
\right).
\label{eq:Xi-law}
\end{equation}
\end{proposition}

By \eqref{eq:Xi-law}, the conditional standard deviation of $\Xi_{kj}$ is at most
$n^{-1}\norm{E_{\cdot j}}_2$, so a Gaussian tail bound at level $t+2\log p$ gives
$|\Xi_{kj}|\le n^{-1}\norm{E_{\cdot j}}_2\sqrt{2(t+2\log p)}$ with conditional, and
hence unconditional, probability at least $1-2e^{-t}/p^2$.  A union bound over
the $p^2$ entries and \cref{lem:uniform-column} give the following bound; the cross product of
$\sqrt{\log p+t}$ and $\sqrt{\log\log n}$ is absorbed by $2ab\le a^2+b^2$.

\begin{lemma}[Residual cross terms]
\label[lemma]{lem:score-remainder}
For any $t\ge0$, with probability at least $1-Ce^{-t}$, we have
\[
\norm{\Xi}_{\max}
\le
C\frac{\log p+t+\log\log n}{n}.
\]
\end{lemma}

\begin{proposition}[Nonasymptotic efficient expansion]
\label[proposition]{prop:expansion}
For any $t\ge0$, with probability at least $1-Ce^{-t}$, we have
\begin{equation}
\left\|
\widehat\Sigma^{\NS}-\Sigma
-\frac1n\sum_{i=1}^n\Psi_\Sigma(Z_i)
\right\|_{\max}
\le
C\frac{\log p+t+\log\log n}{n}.
\label{eq:efficient-expansion}
\end{equation}
\end{proposition}

By \cref{prop:decomposition}, it suffices to bound $R_n$.  On the event of
\cref{lem:uniform-column}, since $B\succeq0$,
\[
\norm{B}_{\max}
\le
\max_jB_{jj}
=
\frac1n\max_j\norm{E_{\cdot j}}_2^2
\le
C\frac{\log p+t+\log\log n}{n}.
\]
Since $\Delta_B$ is diagonal and $|\Sigma_{jk}|\le1$,
$\norm{\Delta_B\Sigma+\Sigma\Delta_B}_{\max}\le2\norm{B}_{\max}$.  Thus
\eqref{eq:R} gives $\norm{R_n}_{\max}\le2\norm{\Xi}_{\max}+2\norm{B}_{\max}$.
Intersecting with the event of \cref{lem:score-remainder} proves \cref{prop:expansion}.

For the oracle, we expand the division by the sample standard deviations to
first order, which gives the same leading term.  This needs sample variances
within a constant factor of one, which holds on an event of probability at
least $1-Ce^{-t}$ once $\log p+t\le cn$; the score columns have a fixed
norm, so $\widehat\Sigma^{\NS}$ needed no such event.  On the same event, the entries
of the latent sample covariance matrix differ from those of $\Sigma$ by at most
$C\sqrt{(\log p+t)/n}$, and the sample means are at most of this size.  The
second-order remainder of the expansion is quadratic in these deviations, and
the centering correction consists of products of sample means, so each is at
most $C(\log p+t)/n$.

\begin{lemma}[Oracle expansion]
\label[lemma]{lem:oracle-expansion}
There is a universal constant $c>0$ such that, if $\log p+t\le cn$, then with
probability at least $1-Ce^{-t}$ we have
\[
\Bigl\|\widehat R^G-\Sigma-\frac1n\sum_{i=1}^n\Psi_\Sigma(Z_i)\Bigr\|_{\max}
\le
C\frac{\log p+t}{n}.
\]
\end{lemma}

To prove \cref{cor:oracle}, let $c$ be the constant of
\cref{lem:oracle-expansion}.  If $\log p+t>cn$,
then, since both matrices are correlation matrices,
$\norm{\widehat\Sigma^{\NS}-\widehat R^G}_{\max}\le2\le(2/c)(\log p+t)/n$.
Assume $\log p+t\le cn$.  Then
\[
\widehat\Sigma^{\NS}-\widehat R^G
=
\Bigl(\widehat\Sigma^{\NS}-\Sigma-\frac1n\sum_{i=1}^n\Psi_\Sigma(Z_i)\Bigr)
-\Bigl(\widehat R^G-\Sigma-\frac1n\sum_{i=1}^n\Psi_\Sigma(Z_i)\Bigr),
\]
and on the intersection of the events of \cref{prop:expansion} and
\cref{lem:oracle-expansion}, the max norm of the right side is at most
$C(\log p+t+\log\log n)/n$.  This proves \cref{cor:oracle}.

The limit in \cref{prop:loglog} comes from the mean of the difference.  Among
the terms of the two remainders, only the last term of $R_n$ in \eqref{eq:R} contributes a mean of order
$\log\log n/n$: its $(j,k)$ entry has mean
$-\Sigma_{jk}\E\norm{E_{\cdot j}}_2^2/n$.  By contrast, $\Xi$ has mean zero and,
for fixed $|\Sigma_{jk}|<1$, the means of $B_{jk}$ and of the oracle's remainder
are at most of order $1/n$ (\cref{app:max}).

\begin{proposition}[Mean shift from the oracle]
\label[proposition]{prop:shift}
Let $j\ne k$ with $|\Sigma_{jk}|<1$, and write $\rho=\Sigma_{jk}$, $m_n=\E\norm{E_{\cdot j}}_2^2$ and $\zeta_n=n(\widehat\Sigma^{\NS}_{jk}-\widehat R^G_{jk})$.  Then
\[
|\E\zeta_n+\rho m_n|\le C_\rho
\qquad\text{and}\qquad
\E|\zeta_n+\rho m_n|\le C_\rho(1+\sqrt{m_n}),
\]
where $m_n$ does not depend on $j$ and $C_\rho$ depends only on $\rho$.
\end{proposition}

Since $m_n/\log\log n\to1$ by \cref{lem:uniform-column}, dividing the second bound by $\log\log n$ and applying the triangle inequality proves \cref{prop:loglog}.

\subsection{Proofs of the restricted-eigenvalue corollaries}
\label{sec:re-proof}

\Cref{cor:oracle} compares $\widehat\Sigma^{\NS}$ with the oracle.  It
remains to compare the oracle with $\Sigma$.

\begin{lemma}[Design-norm comparison for the oracle]
\label[lemma]{lem:oracle-design}
For any $t\ge0$, with probability at least $1-Ce^{-t}$, we have
\[
\left|\sqrt{v^\top\widehat R^Gv}-\sqrt{v^\top\Sigma v}\right|
\le
C\sqrt{\frac{\log p+t}{n}}\,\norm{v}_1
\qquad\text{simultaneously for all }v\in\R^p .
\]
\end{lemma}

The matrix-deviation inequality of \citet{LiawMehrabianPlanVershynin2017} gives this comparison for $\widehat\Sigma^{G}$ in place of $\widehat R^G$, because the centered design has the Gram matrix of a Gaussian design with $n-1$ rows.  Column normalization
adds at most $C\sqrt{(\log p+t)/n}\,\norm{v}_1$.

For \cref{thm:NS-RSC}, fix $t\ge0$.  For every $v\in\R^p$,
$|v^\top(\widehat\Sigma^{\NS}-\widehat R^G)v|
\le\norm{\widehat\Sigma^{\NS}-\widehat R^G}_{\max}\norm{v}_1^2$, and for
$x,y\ge0$ we have $(\sqrt x-\sqrt y)^2\le|x-y|$.  Both matrices are positive
semidefinite, so on the event of \cref{cor:oracle}
\begin{equation}
\left|\sqrt{v^\top\widehat\Sigma^{\NS}v}-\sqrt{v^\top\widehat R^Gv}\right|
\le
C\sqrt{\frac{\log p+t+\log\log n}{n}}\,\norm{v}_1
\qquad\text{for all }v\in\R^p .
\label{eq:oracle-transfer}
\end{equation}
On the intersection of this event with that of \cref{lem:oracle-design},
the triangle inequality gives \eqref{eq:NS-RSC-tail}.

For \eqref{eq:NS-RSC}, let $a=\sqrt{v^\top\Sigma v}$ and let
$b=C\sqrt{(\log p+t+\log\log n)/n}\,\norm{v}_1$, so that
$(a-b)_+\le\sqrt{v^\top\widehat\Sigma^{\NS}v}\le a+b$ on the event of
\eqref{eq:NS-RSC-tail}.  For $\eta\in(0,1)$, the inequality
$2ab\le\eta a^2+\eta^{-1}b^2$ gives
$(a+b)^2\le(1+\eta)a^2+(1+\eta^{-1})b^2$ and
$(a-b)_+^2\ge(1-\eta)a^2-(\eta^{-1}-1)b^2$ (for $a<b$ the right side is
nonpositive).  Since $1+\eta^{-1}\le2\eta^{-1}$, these two bounds give
\eqref{eq:NS-RSC}.  This proves \cref{thm:NS-RSC}.

For \cref{cor:NS-RE,cor:oracle-RE}, let $v\in\cC(S,c_0)$ be nonzero with
$|S|\le s$, so that $\norm{v}_1\le(1+c_0)\sqrt s\,\norm{v}_2$.  On the event of
\eqref{eq:NS-RSC-tail}, dividing by $\norm{v}_2$ shows that the ratios
$\sqrt{v^\top Hv}/\norm{v}_2$ for $H=\widehat\Sigma^{\NS}$ and $H=\Sigma$ differ
by at most the right side of \eqref{eq:RE-transfer}.  On the event of \cref{cor:oracle}, the same cone
inequality gives
$|v^\top(\widehat\Sigma^{\NS}-\widehat R^G)v|/\norm{v}_2^2
\le C(1+c_0)^2s(\log p+t+\log\log n)/n$.  Infima over nonzero cone vectors and minima over supports then give the bounds in \cref{cor:NS-RE,cor:oracle-RE}.  The last statement of \cref{cor:NS-RE} absorbs $\log\log n$ into the sample-size constant (\cref{app:re}).

For \cref{cor:sparse-op}, with $r$ and
$\Lambda_s$ as there, let $v$ be an $s$-sparse unit vector, so that $\norm{v}_1\le\sqrt s$ and
$a=\sqrt{v^\top\Sigma v}\le\sqrt{\Lambda_s}$, and let
$\hat a=\sqrt{v^\top\widehat\Sigma^{\NS}v}$.  By \eqref{eq:NS-RSC-tail},
$|\hat a-a|\le r\sqrt s$, so
$|\hat a^2-a^2|\le|\hat a-a|(2a+|\hat a-a|)\le2\sqrt{\Lambda_s}\,r\sqrt s+r^2s$.
This proves \cref{cor:sparse-op}.

\subsection{Proof of the max-norm corollary}
\label{sec:maxnorm-cor-proof}

\Cref{thm:maxnorm} combines \cref{cor:oracle} with an entrywise bound for the
oracle.  Both $\widehat R^G$ and $\Sigma$ are correlation matrices, so their
diagonals agree.  For $j\ne k$, take $v=e_j+e_k$ in \cref{lem:oracle-design};
then $\norm{v}_1=2$ and both square roots there are at most $2$.  Hence
$2|\widehat R^G_{jk}-\Sigma_{jk}|=|v^\top(\widehat R^G-\Sigma)v|$ is at most four
times the absolute difference of the square roots, and the lemma gives the
following bound.

\begin{lemma}[Max-norm bound for the oracle]
\label[lemma]{lem:oracle-max}
For any $t\ge0$, with probability at least $1-Ce^{-t}$,
\[
\norm{\widehat R^G-\Sigma}_{\max}
\le
C\sqrt{\frac{\log p+t}{n}}.
\]
\end{lemma}

On the intersection of the events of \cref{cor:oracle,lem:oracle-max},
the triangle inequality gives \eqref{eq:max-refined}, which proves
\cref{thm:maxnorm}.  For \eqref{eq:max-sharp}, we use
$\log\log n\le2\sqrt{n\log2}\le2\sqrt{n(\log p+t)}$.  If $\log p+t\le n$, then also
$(\log p+t)/n\le\sqrt{(\log p+t)/n}$, so \eqref{eq:max-refined} implies \eqref{eq:max-sharp} on the same event.  If
$\log p+t>n$, then \eqref{eq:max-sharp} holds because
$\norm{\widehat\Sigma^{\NS}-\Sigma}_{\max}\le2\le2\sqrt{(\log p+t)/n}$.

\section{Applications}
\label{sec:applications}

We now apply these results to the two Lasso-type programs of \cref{sec:intro},
for Gaussian copula regression and for sparse inverse correlation matrices.
Both minimize
an $\ell_1$-penalized quadratic loss whose Hessian is the normal-score matrix or
a principal submatrix of it.  The Hessian is positive semidefinite, so both
programs are convex.

As in the analysis of regularized M-estimators by
\citet{NegahbanRavikumarWainwrightYu2012}, the error bounds need two inputs.
First, the regularization parameter $\lambda$ must dominate the $\ell_\infty$
norm of the loss gradient at the target or at a nearby sparse vector.
\Cref{sec:gradient} explains how \cref{cor:oracle} and Gaussian deviation bounds
for the oracle supply this input.  Second, the Hessian must satisfy restricted
strong convexity, here a lower bound on its restricted eigenvalue.  When
$n\ge A\,s\log p$, \cref{cor:NS-RE} with $c_0=3$ and $\eta=1/2$ shows that,
with high probability, this eigenvalue is at least half its population value.  Throughout this section, $A$ denotes a sufficiently large
constant that depends only on the lower bound $\kappa_0$ on the population
restricted eigenvalue.  Given both inputs, the standard deterministic argument
(\cref{app:apps}) bounds the $\ell_2$ error by a multiple of $\sqrt s\,\lambda$
divided by the squared restricted eigenvalue.

\subsection{Gaussian copula regression}
\label{sec:regression}

Let $(Y,X^\top)^\top$ follow \eqref{eq:model} in dimension $p+1$, with
$p\ge2$ covariates.  Write $\Sigma_{XX}$ for the covariate block of $\Sigma$ and
$\Sigma_{XY}$ for the covariate--response column, and partition
$\widehat\Sigma^{\NS}$ in the same way.  The target $\beta^\star$ is a
solution of the normal equations $\Sigma_{XX}\beta^\star=\Sigma_{XY}$ for the
regression of the latent response on the latent covariates.  The
normal-score estimator solves
\[
\widehat\beta
\in
\arg\min_{\beta\in\R^p}
\left\{
\frac12\beta^\top\widehat\Sigma^{\NS}_{XX}\beta
-
(\widehat\Sigma^{\NS}_{XY})^\top\beta
+
\lambda\norm{\beta}_1
\right\}.
\]
This is the normal-score version of the Kendall-based program of
\citet{CaiZhang2018}.  A minimizer exists, because the objective is a penalized
least-squares criterion in the score columns.

\begin{corollary}[Gaussian copula regression]
\label[corollary]{cor:regression}
Suppose that $1\le s\le p$, $\norm{\beta^\star}_0\le s$,
$\kappa_{\Sigma_{XX}}(s,3)\ge\kappa_0>0$ and $n\ge A\,s\log p$.  Then the
choice $\lambda=C_\lambda\sqrt{\log p/n}$, with $C_\lambda$ a sufficiently
large universal constant, gives, with probability at least $1-C/p$,
\begin{equation}
\norm{\widehat\beta-\beta^\star}_2
\le
\frac{C}{\kappa_0^2}
\sqrt{\frac{s\log p}{n}},
\qquad
\norm{\widehat\beta-\beta^\star}_1
\le
\frac{Cs}{\kappa_0^2}
\sqrt{\frac{\log p}{n}}.
\label{eq:reg-rates}
\end{equation}
\end{corollary}

\Citet[Theorem~1]{CaiZhang2018} state the same rates for the
Kendall-based program under the same restricted-eigenvalue condition.  They
also assume uniformly bounded condition numbers of the $s\times s$ principal
submatrices of the joint latent correlation matrix.  Their proof bounds the
gradient at $\beta^\star$ by
\begin{equation}
\norm{\widehat\Sigma_{XX}\beta^\star-\widehat\Sigma_{XY}}_\infty
\le
(1+\norm{\beta^\star}_1)\norm{\widehat\Sigma-\Sigma}_{\max},
\label{eq:reg-score}
\end{equation}
with $\widehat\Sigma$ the sine-transformed Kendall matrix, whose max-norm error
is at most of order $\sqrt{\log p/n}$ \citep[p.~986]{CaiZhang2018}.  Their
argument therefore gives the stated rates only when $\norm{\beta^\star}_1$ is
bounded.  Their assumptions, however, allow $\norm{\beta^\star}_1$ to be of
order $\sqrt s$, for example when $\Sigma_{XX}=I_p$ and the $s$ nonzero entries
of $\beta^\star$ equal $1/(2\sqrt s)$.  \Cref{cor:regression} needs no
bound on $\norm{\beta^\star}_1$ (\cref{sec:gradient}).

\subsection{Gaussian copula graphical models}
\label{sec:graph}

Suppose that $\Sigma$ is invertible and let $\Theta^\star=\Sigma^{-1}$; its
off-diagonal zeros are the missing edges of the conditional independence
graph of the latent Gaussian vector, hence of $X$.  The $j$th column
$\theta^\star_j$ of $\Theta^\star$ satisfies $\Sigma\theta^\star_j=e_j$, so
consider the columnwise program of \citet{LiuLuo2015} with
$\widehat\Sigma^{\NS}$,
\[
\widehat\theta_j
\in
\arg\min_{\theta\in\R^p}
\left\{
\frac12\theta^\top\widehat\Sigma^{\NS}\theta
-e_j^\top\theta
+\lambda\norm{\theta}_1
\right\},
\qquad j=1,\ldots,p,
\]
and let $\widehat\Theta$ have columns $\widehat\theta_1,\ldots,\widehat\theta_p$.
If the objective has no minimizer, which can happen when $\widehat\Sigma^{\NS}$
is singular, set $\widehat\theta_j=0$; on the event used in \cref{app:apps} a
minimizer exists.

\begin{corollary}[Gaussian copula graphical model]
\label[corollary]{cor:graph}
Suppose that $1\le s\le p$, $\max_j\norm{\theta^\star_j}_0\le s$,
$\kappa_\Sigma(s,3)\ge\kappa_0>0$ and $n\ge A\,s\log p$.  Then the choice
$\lambda=C_\lambda\kappa_0^{-1}\sqrt{\log p/n}$, with $C_\lambda$ a
sufficiently large universal constant, gives, with probability at least
$1-C/p$,
\begin{equation}
\max_{j\le p}
\norm{\widehat\theta_j-\theta^\star_j}_2
\le
\frac{C}{\kappa_0^3}
\sqrt{\frac{s\log p}{n}},
\qquad
\max_{j\le p}
\norm{\widehat\theta_j-\theta^\star_j}_1
\le
\frac{Cs}{\kappa_0^3}
\sqrt{\frac{\log p}{n}},
\label{eq:graph-rates}
\end{equation}
and consequently
\[
\frac1p\norm{\widehat\Theta-\Theta^\star}_F^2
\le
C\kappa_0^{-6}\frac{s\log p}{n}.
\]
\end{corollary}

\Cref{cor:graph} also gives a symmetric estimate that recovers the support
of $\Theta^\star$ when its nonzero entries are large enough.  First symmetrize $\widehat\Theta$ as \citet{LiuLuo2015} do,
setting both the $(i,j)$ and $(j,i)$ entries to whichever of
$\widehat\Theta_{ij}$ and $\widehat\Theta_{ji}$ has the smaller absolute value.
Since $\Theta^\star$ is symmetric, this does not increase the max-norm error.  On the event of the corollary, the error is at most the right side of the first bound in \eqref{eq:graph-rates},
which we denote by $r_n$.  Then set to zero all
entries of absolute value at most $r_n$.  The result has exactly the support of
$\Theta^\star$ if every nonzero entry of $\Theta^\star$ exceeds
$2r_n$ in absolute value.

For the sample covariance matrix of observed data with sub-Gaussian or
polynomial tails, \citet[Theorem~2]{LiuLuo2015} obtain the Frobenius rate of
\cref{cor:graph} for the same program.  They also assume eigenvalues of
$\Theta^\star$ bounded away from zero and infinity, an irrepresentable-type
condition and $s^2\log p=o(n)$.  The irrepresentable-type condition is what
keeps $\max_j\norm{\theta^\star_j}_1$ out of their rate
\citep[Remark~3]{LiuLuo2015}.  Under the same conditions they also recover the
support of $\Theta^\star$ without thresholding when its nonzero entries exceed
a multiple of $\max_j\norm{\theta^\star_j}_1\sqrt{\log p/n}$ in absolute value
\citep[Theorem~3]{LiuLuo2015}.  For the normal-score matrix in the Gaussian
copula model, \cref{cor:graph} needs neither the irrepresentable-type condition
nor a bound on the $\ell_1$ norms: for $s$-sparse columns, the restricted-eigenvalue bound and
$n\ge A\,s\log p$ suffice.

\subsection{Gradient bounds through the oracle}
\label{sec:gradient}

The direct way to bound the gradient, the max-norm route, is through
$\norm{\widehat\Sigma^{\NS}-\Sigma}_{\max}$.  With
$\widehat\Sigma^{\NS}$ in place of the Kendall matrix, \eqref{eq:reg-score} and
\cref{thm:maxnorm} bound the regression gradient at $\beta^\star$ by a multiple
of $(1+\norm{\beta^\star}_1)\sqrt{\log p/n}$.  For the columns of
$\Theta^\star$, the factor is $\norm{\theta^\star_j}_1$.  Both
corollaries avoid these factors by comparing the gradient with that of the
oracle loss, in which $\widehat R^G$ replaces $\widehat\Sigma^{\NS}$.

The comparison is made at a nearby sparse vector, the target rescaled by the
latent sample standard deviations to offset the normalization in
$\widehat R^G$ (\cref{app:apps}).  At this vector the oracle's gradient is a pure noise
term: in regression, up to sign and normalization, its entries are sample covariances
between the covariates and the error of the latent regression.  By
Gaussian deviation bounds this term is, with high probability, of order at most
$\sqrt{\log p/n}$ for fixed $\kappa_0$, whatever the $\ell_1$ norm of the
target.  Going from the oracle to $\widehat\Sigma^{\NS}$ changes the gradient by
at most $\norm{\widehat\Sigma^{\NS}-\widehat R^G}_{\max}$ times one plus the
$\ell_1$ norm of the rescaled target.  The first factor is of order at most
$(\log p+\log\log n)/n$ by \cref{cor:oracle} with $t=\log p$.  The
second is of order at most $\sqrt s$ for fixed $\kappa_0$, because the
restricted-eigenvalue bound keeps the $\ell_2$ norm of the $s$-sparse target
bounded.  Once $n\ge A\,s\log p$, their product is therefore also of order at
most $\sqrt{\log p/n}$, the order of $\lambda$ in \cref{cor:regression}.  This
relies on the second-order bound of \cref{cor:oracle}: with a max-norm distance
of order $\sqrt{\log p/n}$ to the oracle, the product could be of order
$\sqrt{s\log p/n}$.

For the columns of $\Theta^\star$, the noise term is of order at most
$\kappa_0^{-1}\sqrt{\log p/n}$, which explains the extra factor $\kappa_0^{-1}$
in $\lambda$ and in the rates of
\cref{cor:graph}.  To compare with the max-norm route,
suppose that the column $\ell_1$ norms are at most $M$.  Then
$\kappa_\Sigma(s,3)\ge M^{-1/2}$ (\cref{app:apps}), so \cref{cor:graph}
with $\max\{\kappa_0,M^{-1/2}\}$ in place of $\kappa_0$ gives a rate of order at
most $M^{1/2}\kappa_0^{-2}\sqrt{s\log p/n}$, whereas the max-norm route gives
$M\kappa_0^{-2}\sqrt{s\log p/n}$.

\section{Discussion}
\label{sec:discussion}

\Cref{sec:intro} named two difficulties: the extreme scores grow with $n$, and
the scores within a column are dependent.  Both are handled at the level of
columns.  The proof of \cref{cor:oracle} controls not the individual errors at
the extreme scores but the Euclidean norm of a whole column's
error, with mean square of order $\log\log n$ (\cref{lem:uniform-column}).  This order
reflects the fluctuations of the latent order statistics accumulated over the
tails, not the size of the extreme scores (\cref{rem:exact-scale}).  The
dependence is handled by treating the column as one object: its error norm is a
Lipschitz function of the latent column, whose entries are iid, so Gaussian
concentration applies.

\Cref{cor:oracle} also transfers other properties of the oracle.  If a quantity changes by
at most $\delta$ under entrywise perturbations of at most
$\epsilon\asymp(\log p+\log\log n)/n$, then its values at
$\widehat\Sigma^{\NS}$ and the oracle differ by at most $\delta$.  A quadratic
form in a unit vector $v$ has $\delta=\epsilon\norm{v}_1^2$.  On the
cone $\cC(S,c_0)$ with $|S|\le s$ this is at most $(1+c_0)^2s\epsilon$, which gives \cref{cor:oracle-RE}; for the
operator norm it grows to $p\epsilon$.

In conclusion, the oracle approximation of \cref{cor:oracle}
gives the normal-score correlation matrix two guarantees for sparse
estimation in Gaussian copula models.  Its restricted eigenvalues
approximate those of $\Sigma$ at Gaussian-design sample sizes.  Its max-norm error is at most of order
$\sqrt{\log p/n}$ with no restriction on $p$ relative to $n$, and when $\log p=o(n)$ this
rate is sharp over the class of correlation matrices.  Coupling each score column
with its latent column reduces the analysis of normal scores to that of a
Gaussian design plus a remainder of second order in max norm.

\subsection*{AI use statement}

The research question, the main results and the proof strategy are the
author's own.  In particular, the central idea of comparing the normal-score
matrix directly with the latent Gaussian oracle (\cref{cor:oracle}), and of
deriving both the restricted-eigenvalue and the max-norm guarantees from that
single comparison, is the author's.  Under the author's direction, AI tools
(Claude and GPT models) helped identify the probabilistic tools used in the
proofs, formulate intermediate lemmas and develop their arguments, propose
\cref{prop:loglog} and the present forms of \cref{cor:regression,cor:graph}, draft the
proofs and the text, and check references.  The author verified the
derivations and restructured the proofs into their present form.
The simulations in \cref{app:sims} use synthetic data only; their code
was written with AI assistance under the author's direction and checked by
the author.  The author takes full responsibility for all content.

\subsection*{Reproducibility statement}

Apart from the simulations of \cref{app:sims}, the paper is
theoretical.  The sampling model and the global assumptions are
stated in \cref{sec:main}; the remaining assumptions are stated in each result or
at the start of its subsection.
\Cref{cor:oracle}, \cref{prop:loglog,prop:expansion},
\cref{thm:NS-RSC,cor:oracle-RE,cor:sparse-op,thm:maxnorm} and
\cref{lem:score-remainder,lem:oracle-max} are proved in \cref{sec:proofs};
all other results are proved in \cref{app:grid,app:max,app:re,app:apps}.
\Cref{app:sims} specifies the designs, estimators and tuning rules of
the simulations.

\bibliographystyle{plainnat}
\bibliography{normal_score}

\appendix
\section{Proofs for Section~\ref{sec:coupling}}
\label[appendix]{app:grid}

This appendix proves \cref{lem:uniform-column}.  It represents the column
error norm as a distance to a fixed set and, up to a factor $\sqrt n$, as a
one-dimensional transport distance between the Gaussian sample and the score
grid.  Comparing the grid with $N(0,1)$ reduces the mean square to known results
for Gaussian samples, and Gaussian concentration with a union bound over the
columns gives the uniform bound.

Unless redefined locally, symbols keep their meaning from the main text
throughout the appendices: $\widetilde Z$, $E$ and $\cN_n$ from
\cref{sec:coupling}; $\widehat\Sigma^{G}_0$, $A$, $B$, $\Delta_0$,
$\Delta_B$, $\Psi_\Sigma$, $\Xi$ and $R_n$ from \cref{sec:max-proof}; $P_n$,
$\widehat\Sigma^{G}$ and $\widehat R^G$ from \cref{sec:oracle}.  The letters
$c$ and $C$ denote universal constants as in \cref{sec:intro}.

Let $q=(q_1,\ldots,q_n)^\top$, and let $\cQ_n$ be the orbit of the
normalized score vector:
\[
\cQ_n=\{\Pi q/\sqrt{\gamma_n}:\Pi\text{ is an }n\times n\text{ permutation
matrix}\}.
\]
Every element of $\cQ_n$ has Euclidean norm $\sqrt n$.

\begin{lemma}[Projection representation]
\label[lemma]{lem:projection}
For any $z\in\R^n$ with distinct coordinates,
\begin{equation}
\cN_n(z)\in\arg\min_{u\in\cQ_n}\norm{z-u}_2 .
\label{eq:projection}
\end{equation}
The distance function $g_n(z):=\operatorname{dist}(z,\cQ_n)$ is $1$-Lipschitz
on $\R^n$, and by \eqref{eq:projection} it equals $\norm{\cN_n(z)-z}_2$
whenever the coordinates of $z$ are distinct.
\end{lemma}

\begin{proof}[Proof of \cref{lem:projection}]
Since every vector in $\cQ_n$ has the same Euclidean norm, minimizing
$\norm{z-u}_2^2$ over $\cQ_n$ is equivalent to maximizing $z^\top u$.  By the
rearrangement inequality, the maximum is attained by pairing the scores with
the coordinates in the same order, which is exactly $\cN_n(z)$.  Distance to a
fixed nonempty set is $1$-Lipschitz.
\end{proof}

The coordinates of a Gaussian column are almost surely distinct, so
\cref{lem:projection} and $\widetilde Z_{\cdot j}=\cN_n(Z_{\cdot j})$
(\cref{sec:coupling}) give $\norm{E_{\cdot j}}_2=g_n(Z_{\cdot j})$ almost
surely for all $j$.  The mean square of this norm is a transport quantity.  Let
$G=(G_1,\ldots,G_n)^\top$ have iid standard normal entries.  Define the
empirical measure of its entries and the uniform measures on the
unnormalized and normalized score grids:
\[
\mu_n=\frac1n\sum_i\delta_{G_i},
\qquad
\nu_n=\frac1n\sum_r\delta_{q_r},
\qquad
\nu_n^*=\frac1n\sum_r\delta_{q_r/\sqrt{\gamma_n}}.
\]
Both $\mu_n$ and $\nu_n^*$ have $n$ atoms of mass $1/n$.  In one dimension,
the monotone coupling is optimal for the quadratic Wasserstein distance $W_2$ \citep[Theorem~2.10]{BobkovLedoux2019}.
Here it pairs the atoms in increasing order, which is the rank matching that
defines $\cN_n$.  Hence, by \cref{lem:projection},
\begin{equation}
\frac1n g_n(G)^2=W_2^2(\mu_n,\nu_n^*).
\label{eq:W2-identity}
\end{equation}
We compare the right side with $W_2^2\{\mu_n,N(0,1)\}$, whose order is known.  The
deterministic grid is close to $N(0,1)$:
\begin{equation}
W_2^2\{\nu_n,N(0,1)\}\le\frac{12}{n},
\qquad n\ge2,
\label{eq:grid-W2}
\end{equation}
proved below.  The empirical measure of a Gaussian sample satisfies
\begin{equation}
\E W_2^2\{\mu_n,N(0,1)\}\le C\,\frac{\log\log n}{n},
\qquad n\ge3,
\label{eq:BL}
\end{equation}
\citep[Corollary~6.14]{BobkovLedoux2019}.
\Citet[Theorem~1, arXiv version]{BerthetFort2020} prove
\begin{equation}
\lim_{n\to\infty}\frac{n}{\log\log n}\,
\E W_2^2\{\mu_n,N(0,1)\}=1 .
\label{eq:BFexact}
\end{equation}
The bound \eqref{eq:BL} is the only source of $\log\log n$ in the proof of
\cref{cor:oracle}; the limit \eqref{eq:BFexact} is used only for the
limit in \cref{lem:uniform-column}, on which \cref{prop:loglog} relies.

\begin{proof}[Proof of \cref{lem:uniform-column}]
Recall that $\norm{E_{\cdot j}}_2=g_n(Z_{\cdot j})$ almost surely for all $j$.  Each
latent column has distribution $N_n(0,I_n)$, so
$\E\norm{E_{\cdot j}}_2^2=\E g_n(G)^2$ for every $j$.

\emph{Mean square.}  To pass from $\nu_n^*$ in \eqref{eq:W2-identity} to $N(0,1)$, we go
through the unnormalized grid $\nu_n$.  Monotone pairing gives
$W_2(\nu_n,\nu_n^*)=|1-\sqrt{\gamma_n}|$.
Since $\nu_n$ and $N(0,1)$ have second moments $\gamma_n$ and $1$, the
reverse triangle inequality in $L^2$ under any coupling gives
$|1-\sqrt{\gamma_n}|\le W_2\{\nu_n,N(0,1)\}$.  Hence, by the triangle
inequality for $W_2$ and \eqref{eq:grid-W2},
\[
\bigl|W_2(\mu_n,\nu_n^*)-W_2\{\mu_n,N(0,1)\}\bigr|
\le W_2\{\nu_n^*,N(0,1)\}
\le2W_2\{\nu_n,N(0,1)\}
\le\sqrt{48/n}.
\]
Multiply by $\sqrt n$ and take $L^2$ norms.  By \eqref{eq:W2-identity},
\[
\Bigl|\bigl\{\E g_n(G)^2\bigr\}^{1/2}
-\bigl[n\,\E W_2^2\{\mu_n,N(0,1)\}\bigr]^{1/2}\Bigr|\le\sqrt{48}.
\]
By \eqref{eq:BL}, this gives $\E g_n(G)^2\le2C\log\log n+96$.  Since
$\log\log n\ge\log\log3>0$ for $n\ge3$, the constant term is absorbed and
$\E g_n(G)^2\le C\log\log n$.  Dividing the display by $\sqrt{\log\log n}\to\infty$ and
using \eqref{eq:BFexact} gives $\E g_n(G)^2/\log\log n\to1$.

\emph{Uniform bound.}  Since $g_n$ is $1$-Lipschitz by
\cref{lem:projection}, Gaussian concentration \citep[Section~5.4]{BoucheronLugosiMassart2013} and Jensen's inequality with
the mean-square bound give, for any $x\ge0$,
\[
\Pp\bigl\{g_n(Z_{\cdot j})\ge\sqrt{C\log\log n}+\sqrt{2x}\bigr\}\le e^{-x}.
\]
Take $x=t+\log p$ and apply a union bound over the $p$ columns: the bound
fails with probability at most $pe^{-t-\log p}=e^{-t}$, and
$\sqrt{2(t+\log p)}\le2\sqrt{\log p+t}$ gives \eqref{eq:uniform-column}.
\end{proof}

\begin{proof}[Proof of \eqref{eq:grid-W2}]
We bound the interior cells of the quantile grid through a derivative bound
for $Q=\Phi^{-1}$ and the extreme cell through a logarithmic integral.  Let
$\phi=\Phi'$ and $a=\sqrt{\pi/2}$.  Since $\nu_n$ has $n$ atoms of equal mass
$1/n$ and $N(0,1)$ has quantile function $Q$, the monotone coupling gives
\[
W_2^2\left(\nu_n,N(0,1)\right)
=\sum_{r=1}^n\int_{(r-1)/n}^{r/n}\left\{Q(u)-q_r\right\}^2du ,
\qquad q_r=Q\{r/(n+1)\}.
\]
Both $Q$ and the grid are antisymmetric about $u=1/2$, so it suffices to bound
the sum over $r\le\lceil n/2\rceil$ and double it.  For odd $n$ the middle
cell is then counted twice, which only enlarges the bound.

For $x\ge0$, the substitution $y=x+z$ gives
\[
\frac{\Phi(-x)}{\phi(x)}
=\int_0^\infty e^{-xz-z^2/2}\,dz
\le\int_0^\infty e^{-z^2/2}\,dz=a .
\]
With $x=|Q(u)|$ and $u=\Phi(-x)$ this reads $Q'(u)=1/\phi(Q(u))\le a/u$ for
$0<u\le1/2$, and the symmetry $Q(1-u)=-Q(u)$ then gives
\begin{equation}
Q'(u)\le\frac{a}{u\wedge(1-u)},
\qquad 0<u<1 .
\label{eq:Qprime}
\end{equation}

\emph{Interior cells.}  Fix $2\le r\le\lceil n/2\rceil$ and
$u\in[(r-1)/n,r/n]$.  Both $u$ and $r/(n+1)$ lie in this cell, so
$|u-r/(n+1)|\le1/n$, while $u\wedge(1-u)\ge(r-1)/n$ on the cell because
$2r\le n+1$.  The mean value theorem and \eqref{eq:Qprime} give
$\{Q(u)-q_r\}^2\le a^2/(r-1)^2$; integrating over the cell of length $1/n$
and summing over $r$ yields
\[
\sum_{r=2}^{\lceil n/2\rceil}\int_{(r-1)/n}^{r/n}\{Q(u)-q_r\}^2du
\le\frac{a^2}{n}\sum_{k\ge1}\frac1{k^2}=\frac{a^2\pi^2}{6n}.
\]

\emph{Extreme cell.}  For $0<u,v\le1/2$, integrating \eqref{eq:Qprime} gives
$|Q(u)-Q(v)|\le a|\log(u/v)|$.  Since $n\ge2$, the extreme cell $(0,1/n]$ lies
in $(0,1/2]$.  Taking $v=1/(n+1)$ and substituting $w=(n+1)u$ gives
\[
\int_0^{1/n}\{Q(u)-q_1\}^2du
\le\frac{a^2}{n+1}\int_0^{1+1/n}\log^2w\,dw
\le\frac{a^2(2+n^{-3})}{n+1}
\le\frac{2a^2}{n},
\]
since $\int_0^1\log^2w\,dw=2$ and $0\le\log w\le1/n$ on $[1,1+1/n]$.

Adding the two contributions and doubling gives
\[
W_2^2\left(\nu_n,N(0,1)\right)
\le\frac{2a^2}{n}\left(2+\frac{\pi^2}6\right)
=\frac{\pi(2+\pi^2/6)}{n}
<\frac{12}{n},
\qquad n\ge2 .
\]
\end{proof}

\begin{remark}
\label[remark]{rem:grid-gap}
Bounding $\{Q(u)-q_1\}^2$ on the extreme cell by $2Q(u)^2+2q_1^2$, instead
of integrating the logarithm, gives only $O(\log n/n)$.  In the proof of
\cref{lem:uniform-column} this term would dominate
$\E W_2^2(\mu_n,N(0,1))\asymp\log\log n/n$: the limit in the lemma would not
follow, and $\log n$ would replace $\log\log n$ in the remainder of
\cref{cor:oracle} and hence of \cref{thm:NS-RSC,thm:maxnorm}.
\end{remark}

\begin{remark}[Origin of the $\log\log n$]
\label[remark]{rem:exact-scale}
The $\log\log n$ comes from the fluctuations of the Gaussian order statistics,
accumulated over the tails.  By \eqref{eq:W2-identity},
$g_n(G)^2$ is the sum over $r$ of the squared distance between the $r$th order
statistic of $G$ and the $r$th normalized score.  For $r\le n/2$, the variance
of the $r$th order statistic from either end is of the order of its
delta-method value $u(1-u)/\{n\phi(\Phi^{-1}(u))^2\}$ at $u=r/n$, where
$\phi=\Phi'$.  By the Mills ratio, $\phi(\Phi^{-1}(u))$ is of order $u\sqrt{\log(1/u)}$ for
$0<u\le1/2$, so this order is $1/\{r\log(n/r)\}$.  Comparison with
$\int_1^{n/2}dr/\{r\log(n/r)\}=\log\log n-\log\log2$ shows that these variances
sum to order $\log\log n$.  The extreme scores are of order $\sqrt{\log n}$, but
the $r=1$ term of this sum is of order $1/\log n$.
\end{remark}

\section{Proofs for Section~\ref{sec:max-proof}}
\label[appendix]{app:max}

This appendix proves \cref{prop:decomposition,lem:oracle-expansion}, and then \cref{prop:shift}.
The first gives the exact decomposition and the conditional Gaussian law;
the second controls the remainder of the oracle expansion using Gaussian
moment bounds.  The proof of \cref{prop:shift} combines both with Gaussian
concentration of the column-error norms and a bound on the product of two
column errors.

\begin{proof}[Proof of \cref{prop:decomposition}]
We find the diagonal of $A$ from the fixed column norms, split $A$ by
conditioning on one column of $Z$ at a time, and substitute both into the
expansion of $\widehat\Sigma^{\NS}$.  Let $a_j=A_{jj}$.  Each column of $\widetilde Z$ has squared norm $n$, so
$(\widehat\Sigma^{\NS})_{jj}=1$, and
$\widehat\Sigma^{\NS}=\widehat\Sigma^{G}_0+A+A^\top+B$ gives
\begin{equation}
(\widehat\Sigma^{G}_0)_{jj}+2a_j+B_{jj}=1,
\qquad
a_j=-\frac12\{(\Delta_0)_{jj}+B_{jj}\}.
\label{eq:a}
\end{equation}
For fixed $j$, the Gaussian conditional decomposition of $Z_{\cdot k}$ given
$Z_{\cdot j}$ gives
\[
Z_{\cdot k}
=
\Sigma_{kj}Z_{\cdot j}+W_{\cdot k}^{(j)},
\]
where $W_{\cdot k}^{(j)}$ is independent of $Z_{\cdot j}$ and has covariance
$(1-\Sigma_{jk}^2)I_n$.  The definition of $\Xi$ then
gives
\[
A_{kj}=\Sigma_{kj}a_j+\Xi_{kj},
\qquad
A=\Sigma\operatorname{Diag}(a_1,\ldots,a_p)+\Xi,
\qquad
\Xi_{kj}=\frac1n\bigl(W_{\cdot k}^{(j)}\bigr)^\top E_{\cdot j}.
\]
In particular $\Xi_{jj}=0$, since $W_{\cdot j}^{(j)}=0$.  Moreover,
$E_{\cdot j}$ is a function of $Z_{\cdot j}$, and $W_{\cdot k}^{(j)}$ is
independent of $Z_{\cdot j}$.  Given $Z_{\cdot j}$, the last
expression is therefore centered Gaussian with variance
$n^{-2}(1-\Sigma_{jk}^2)\norm{E_{\cdot j}}_2^2$, which is \eqref{eq:Xi-law}.
Substituting the identity for $A$ and \eqref{eq:a} into
$\widehat\Sigma^{\NS}=\widehat\Sigma^{G}_0+A+A^\top+B$ gives
\[
\widehat\Sigma^{\NS}-\Sigma
=
(\widehat\Sigma^{G}_0-\Sigma)-\frac12(\Delta_0\Sigma+\Sigma\Delta_0)+R_n .
\]
The $(j,k)$ entry of the first two terms is
$n^{-1}\sum_i\{Z_{ij}Z_{ik}-\tfrac12\Sigma_{jk}(Z_{ij}^2+Z_{ik}^2)\}
=n^{-1}\sum_i\psi_{jk}(Z_i)$, which gives \eqref{eq:R}.
\end{proof}

The proofs of \cref{lem:oracle-expansion,prop:shift} use the following tail
property.

\begin{lemma}[Sub-exponential entries]
\label[lemma]{lem:leading-process}
Let $Z\sim N_p(0,\Sigma)$.  The entries of $\Psi_\Sigma(Z)$ and of
$ZZ^\top-\Sigma$ are centered and sub-exponential with universal constants.
\end{lemma}

\begin{proof}[Proof of \cref{lem:leading-process}]
Since $Z_jZ_k=\frac14\{(Z_j+Z_k)^2-(Z_j-Z_k)^2\}$ and
$\operatorname{Var}(Z_j\pm Z_k)\le4$, every product $Z_jZ_k$ is a combination
of two squared standard normal variables with coefficients at most one in
absolute value.  Such squares are sub-exponential, $\E Z_jZ_k=\Sigma_{jk}$ and
$|\Sigma_{jk}|\le1$, which gives both claims.
\end{proof}

\begin{proof}[Proof of \cref{lem:oracle-expansion}]
We first bound the entries of $\widehat\Sigma^{G}-\Sigma$ and the sample means,
and then expand the normalization to first order, with a second-order remainder.  Let $c>0$ be a small
universal constant, fixed below, and assume $\log p+t\le cn$.  Let
$\bar Z=n^{-1}\sum_iZ_i$, so that
$\widehat\Sigma^{G}=\widehat\Sigma^{G}_0-\bar Z\bar Z^\top$.

\emph{Entrywise bounds.}  By
\cref{lem:leading-process}, every entry of $\widehat\Sigma^{G}_0-\Sigma$ is
an average of $n$ independent centered sub-exponential variables with
universal constants.  Bernstein's inequality
\citep[Corollary~2.8.3]{Vershynin2018} bounds each such average by
$C\{\sqrt{x/n}+x/n\}$ with probability at least $1-2e^{-x}$; take
$x=t+2\log p$ and a union bound over the $p^2$ entries.  Each
$\bar Z_j\sim N(0,1/n)$, so a Gaussian tail bound and a union bound over $j$
give $\norm{\bar Z}_\infty\le C\sqrt{(\log p+t)/n}$ with probability at least
$1-e^{-t}$.  Since
$\norm{\widehat\Sigma^{G}-\Sigma}_{\max}\le\norm{\widehat\Sigma^{G}_0-\Sigma}_{\max}+\norm{\bar Z}_\infty^2$
and $(\log p+t)/n\le c\le1$, with probability at least $1-Ce^{-t}$,
\[
\varepsilon:=\norm{\widehat\Sigma^{G}-\Sigma}_{\max}
\le
C\sqrt{\frac{\log p+t}{n}},
\qquad
\norm{\bar Z}_\infty^2\le C\frac{\log p+t}{n}.
\]
Once $c$ is small enough, $\varepsilon\le1/2$.

\emph{Normalization.}  Let $f(u,v,w)=u(vw)^{-1/2}$, so that
$\widehat R^G_{jk}=f(\widehat\Sigma^{G}_{jk},\widehat\Sigma^{G}_{jj},\widehat\Sigma^{G}_{kk})$
and $\Sigma_{jk}=f(\Sigma_{jk},1,1)$.  The gradient of $f$ at
$(\Sigma_{jk},1,1)$ is $(1,-\frac12\Sigma_{jk},-\frac12\Sigma_{jk})$, and its
second derivatives are bounded on
$[-\frac32,\frac32]\times[\frac12,\frac32]^2$, a convex set that contains both
points.  By Taylor's formula, $\widehat R^G_{jk}-\Sigma_{jk}$ differs by at most
$C\varepsilon^2$ from
\[
(\widehat\Sigma^{G}-\Sigma)_{jk}
-\frac{\Sigma_{jk}}2\bigl(\widehat\Sigma^{G}_{jj}+\widehat\Sigma^{G}_{kk}-2\bigr)
=
\frac1n\sum_{i=1}^n\psi_{jk}(Z_i)
-\bar Z_j\bar Z_k+\frac{\Sigma_{jk}}2\bigl(\bar Z_j^2+\bar Z_k^2\bigr),
\]
where the equality substitutes
$\widehat\Sigma^{G}=\widehat\Sigma^{G}_0-\bar Z\bar Z^\top$.  Since
$|\Sigma_{jk}|\le1$, the terms in $\bar Z$ are at most
$2\norm{\bar Z}_\infty^2$ in absolute value.  Together with
$\varepsilon^2\le C(\log p+t)/n$, this gives the stated bound.
\end{proof}

\begin{remark}[Comparison with the earlier uniform remainder]
\label[remark]{rem:ZG-comparison}
\Citet[Appendix~F]{ZhaoGenest2019} expand $\widehat\Sigma^{\NS}$ around $\Sigma$
in the Gaussian copula model \eqref{eq:model}.  Their entrywise remainder bound
holds with probability at least $1-C/p^2$ and is of order
\[
\frac{\log p\,\log^2n+(\log p)^{3/2}}{n}
\qquad\text{under}\qquad
\log p=o(n),
\quad
\log n=O(p)
\]
\citep[Theorem~F.1]{ZhaoGenest2019}.  Relative to the leading scale
$\sqrt{\log p/n}$ this leaves the factors $\sqrt{\log p}\,\log^2n/\sqrt n$ and
$\log p/\sqrt n$, so the bound is negligible if and only if
$\log p=o(\sqrt n)$.  For $t\lesssim\log p$, the remainder in \eqref{eq:efficient-expansion} is
negligible relative to the same scale whenever $\log p=o(n)$.
Their expansion has the same leading term as \cref{lem:oracle-expansion}.
Using it in place of \cref{prop:expansion} in the proof of \cref{cor:oracle},
with $t=2\log p$ in \cref{lem:oracle-expansion}, bounds
$\|\widehat\Sigma^{\NS}-\widehat R^G\|_{\max}$ by a constant multiple of
their remainder bound, with probability at least $1-C/p^2$ under their
hypotheses.  The argument of \cref{sec:re-proof} then gives the final
assertion of \cref{cor:NS-RE} once $n\ge A's\log p\,\{\log^2n+(\log p)^{1/2}\}$, where
$A'=C(1+c_0)^2/(\eta\kappa_0)^2$.
\end{remark}

\begin{proof}[Proof of \cref{prop:shift}]
With $\rho$, $m_n$ and $\zeta_n$ as in \cref{prop:shift}, we bound
$\zeta_n+\rho m_n$ in mean and in $L^1$.  Since
$E_{\cdot j}=\cN_n(Z_{\cdot j})-Z_{\cdot j}$ and the latent columns have the same
distribution, $m_n$ is the same for columns $j$ and $k$.
Only the columns $j$ and $k$ enter, so we may take $p=2$.  For $n$
below a universal constant both bounds hold trivially, since
$|\zeta_n|\le2n$ and $m_n\le C\log\log n$ by \cref{lem:uniform-column}; assume
that $n$ is large.  Write $\omega_j=\norm{E_{\cdot j}}_2$ and similarly
$\omega_k$, so that $B_{jk}=n^{-1}E_{\cdot j}^\top E_{\cdot k}$ and
$B_{jj}=n^{-1}\omega_j^2$, and let
$U^G=\widehat R^G-\Sigma-n^{-1}\sum_i\Psi_\Sigma(Z_i)$.  Subtracting
$\widehat R^G-\Sigma=n^{-1}\sum_i\Psi_\Sigma(Z_i)+U^G$ from \eqref{eq:R},
multiplying by $n$ and adding $\rho m_n$ gives
\[
\zeta_n+\rho m_n
=n(\Xi_{jk}+\Xi_{kj})+E_{\cdot j}^\top E_{\cdot k}
-\frac\rho2\{(\omega_j^2-m_n)+(\omega_k^2-m_n)\}-nU^G_{jk}.
\]
We bound the four kinds of terms in $L^1$; the cross terms and the diagonal
terms have mean zero.

\emph{Cross terms.}  By \eqref{eq:Xi-law}, $\E(\Xi_{kj}\mid Z_{\cdot j})=0$
and $\E(n\Xi_{kj})^2=(1-\rho^2)m_n\le m_n$, so
$\E|n\Xi_{kj}|\le\sqrt{m_n}$, and likewise for $\Xi_{jk}$.

\emph{Diagonal terms.}  By \cref{lem:projection}, $\omega_j$ is almost
surely equal to a $1$-Lipschitz function of the standard Gaussian vector
$Z_{\cdot j}$, so Gaussian concentration gives $\Pp(|\omega_j-\mu|\ge\tau)\le2e^{-\tau^2/2}$ for
$\mu=\E\omega_j$ and all $\tau\ge0$, hence $\operatorname{Var}(\omega_j)\le4$.
Since $\omega_j^2-m_n=(\omega_j-\mu)(\omega_j+\mu)-\operatorname{Var}(\omega_j)$
and $\E(\omega_j+\mu)^2\le4m_n$ because $\mu^2\le m_n$, the Cauchy--Schwarz
inequality gives
$\E|\omega_j^2-m_n|\le4\sqrt{m_n}+4$.

\emph{Product of the column errors.}  We show that
$\sum_i\E|E_{ij}E_{ik}|\le C_\rho$.  Fix a row $i$, condition on
$(Z_{ij},Z_{ik})=(x,y)$, and let $u=\Phi(x)$, $Q=\Phi^{-1}$ and
$\hat u=R_{ij}/(n+1)$, so that $q_{R_{ij}}=Q(\hat u)$ by \eqref{eq:scores} and $x=Q(u)$.  The other rows are
independent of row $i$, so $R_{ij}-1$ is conditionally binomial with
parameters $n-1$ and $u$.  Hence $\E(\hat u/u\mid x,y)=\{1+(n-1)u\}/\{(n+1)u\}$,
and the identity $\E\{1/(1+K)\}=\{1-(1-u)^n\}/(nu)$ for $K$ binomial with
parameters $n-1$ and $u$ gives $\E(u/\hat u\mid x,y)=(n+1)\{1-(1-u)^n\}/n\le(n+1)/n$.  With
$\log^2z\le4\sinh^2(\tfrac12\log z)=z+z^{-1}-2$ for $z>0$, this gives
\[
\E\Bigl\{\log^2\frac{\hat u}u\Bigm|x,y\Bigr\}
\le\frac1{(n+1)u}-\frac{n-1}{n(n+1)}\le\frac1{nu},
\]
and, since $n+1-R_{ij}$ has the same law with $1-u$ in place of $u$,
$\E[\log^2\{(1-\hat u)/(1-u)\}\mid x,y]\le1/\{n(1-u)\}$.  By \eqref{eq:Qprime},
$v(1-v)Q'(v)\le\sqrt{\pi/2}$ for $0<v<1$, so $Q$ is $\sqrt{\pi/2}$-Lipschitz
as a function of $\log\{v/(1-v)\}$.  Between $u$ and $\hat u$ this logarithm changes
by $\log(\hat u/u)-\log\{(1-\hat u)/(1-u)\}$, so $(a-b)^2\le2a^2+2b^2$ and the two bounds
above give
\[
\E[\{Q(\hat u)-x\}^2\mid x,y]
\le\pi\Bigl\{\frac1{nu}+\frac1{n(1-u)}\Bigr\}
=\frac{\pi}{nu(1-u)} .
\]

Now $E_{ij}=\gamma_n^{-1/2}\{Q(\hat u)-x\}+(\gamma_n^{-1/2}-1)x$.  The proof of
\cref{lem:uniform-column} and \eqref{eq:grid-W2} give
$|1-\sqrt{\gamma_n}|\le\sqrt{12/n}$, so $\gamma_n\ge1/4$ and
$(\gamma_n^{-1/2}-1)^2\le48/n$ once $n\ge48$.  As $x^2\Phi(x)\Phi(-x)\le1/2$
by Chebyshev's inequality, it follows that $\E(E_{ij}^2\mid x,y)\le Ch(x)^2/n$ with
$h(x)=\{\Phi(x)\Phi(-x)\}^{-1/2}$, and likewise
$\E(E_{ik}^2\mid x,y)\le Ch(y)^2/n$.  The conditional Cauchy--Schwarz
inequality and summation over the $n$ rows give
$\sum_i\E|E_{ij}E_{ik}|\le C\,\E\{h(Z_{1j})h(Z_{1k})\}$.  Integrating the
normal density over $[z,z+1/(1+z)]$ gives $\Phi(-z)\ge ce^{-z^2/2}/(1+z)$ for
$z\ge0$.  Taking $z=|x|$ and using $\Phi(|x|)\ge1/2$ gives
$h(x)\le C(1+|x|)^{1/2}e^{x^2/4}$.  Since
$x^2-2\rho xy+y^2\ge(1-|\rho|)(x^2+y^2)$, the density of $(Z_{1j},Z_{1k})$ is
at most $C_\rho\exp\{-(x^2+y^2)/(2+2|\rho|)\}$.  Since
$|\rho|<1$, we have $1/(2+2|\rho|)>1/4$, so the expectation is at most
$C_\rho$, and hence $\sum_i\E|E_{ij}E_{ik}|\le C_\rho$.

\emph{Oracle remainder.}  \Cref{lem:oracle-expansion} with $p=2$ gives
$\Pp\{|nU^G_{jk}|>C_0(\log2+t)\}\le Ce^{-t}$ for $0\le t\le cn-\log2$.
Integrating this tail bounds $\E\min\{|nU^G_{jk}|,T\}$ by a constant, where
$T=C_0cn$ is the threshold at $t=cn-\log2$.  Since $|nU^G_{jk}|\le2n+|\sum_i\psi_{jk}(Z_i)|$,
\cref{lem:leading-process} gives $\E(nU^G_{jk})^2\le Cn^2$, and the
Cauchy--Schwarz inequality bounds the expectation of $|nU^G_{jk}|$ on the
event $\{|nU^G_{jk}|>T\}$ by
$Cn\,\Pp(|nU^G_{jk}|>T)^{1/2}\le Cne^{-cn/2}$.  Hence $\E|nU^G_{jk}|\le C$.

Adding the four bounds gives $\E|\zeta_n+\rho m_n|\le C_\rho(1+\sqrt{m_n})$,
and taking expectations in the display for $\zeta_n+\rho m_n$, where the cross
terms and the diagonal terms have mean zero, gives
$|\E\zeta_n+\rho m_n|\le C_\rho$.
\end{proof}

\section{Proofs for Sections~\ref{sec:maxnorm} and~\ref{sec:re-proof}}
\label[appendix]{app:re}

This appendix proves \cref{lem:oracle-design}, the last statement of
\cref{cor:NS-RE} and \cref{prop:maxnorm-lower}.  The lemma rests on a
matrix-deviation inequality for Gaussian matrices, applied with $n-1$ rows, the corollary on a bound for
$\log\log n$ in terms of $\log p$, and the proposition on a known limit for the
oracle, which \cref{cor:oracle} transfers.

Let $G$ be an $m\times p$ matrix with iid standard normal entries.
\Citet[Theorem~1.4 of the arXiv version]{LiawMehrabianPlanVershynin2017}
prove that for any
bounded $\mathcal T\subset\R^p$ and any $u\ge0$, with probability at least
$1-e^{-u^2}$,
\begin{equation}
\sup_{x\in\mathcal T}
\left|\norm{Gx}_2-\sqrt m\,\norm{x}_2\right|
\le
C\{w(\mathcal T)+u\operatorname{rad}(\mathcal T)\},
\label{eq:LMPV}
\end{equation}
where $w(\mathcal T)=\E\sup_{x\in\mathcal T}g^\top x$ for $g\sim N_p(0,I_p)$
and $\operatorname{rad}(\mathcal T)=\sup_{x\in\mathcal T}\norm{x}_2$.

\begin{lemma}[Gaussian design comparison]
\label[lemma]{lem:gaussian-design}
Let $Z'$ be an $m\times p$ matrix whose rows are iid $N_p(0,\Sigma)$.  For any
$t\ge0$, with probability at least $1-e^{-t}$, we have
\[
\left|\frac{\norm{Z'v}_2}{\sqrt m}-\sqrt{v^\top\Sigma v}\right|
\le
C\sqrt{\frac{\log p+t}{m}}\,\norm{v}_1
\qquad\text{simultaneously for all }v\in\R^p .
\]
\end{lemma}

\begin{proof}[Proof of \cref{lem:gaussian-design}]
Since only the law of $Z'$ enters, we may take $Z'=G\Sigma^{1/2}$.  Apply
\eqref{eq:LMPV}
to $\mathcal T=\Sigma^{1/2}B_1^p$, the image of the unit $\ell_1$ ball.  For $x=\Sigma^{1/2}v$, $\norm{Gx}_2=\norm{Z'v}_2$ and
$\norm{x}_2=\sqrt{v^\top\Sigma v}$.  Since $\diag(\Sigma)=\one$,
$v^\top\Sigma v\le\norm{v}_1^2$, so $\operatorname{rad}(\mathcal T)\le1$.  By
$\ell_1$--$\ell_\infty$ duality, $w(\mathcal T)=\E\norm{\Sigma^{1/2}g}_\infty$.
The $p$ coordinates of $\Sigma^{1/2}g$ are standard normal, so the Gaussian
maximal inequality for them and their negatives gives
$w(\mathcal T)\le\sqrt{2\log(2p)}\le2\sqrt{\log p}$ for $p\ge2$.  Take
$u=\sqrt t$.  By $2\sqrt{\log p}+\sqrt t\le3\sqrt{\log p+t}$ and homogeneity
in $v$, the stated bound holds with probability at least $1-e^{-t}$.
\end{proof}

\begin{proof}[Proof of \cref{lem:oracle-design}]
The centered design $P_nZ$ is, up to an isometry, a Gaussian design with $n-1$
rows.  We apply \cref{lem:gaussian-design} to that design and then normalize its
columns.  The projection $P_n$ has rank $n-1$, so $P_n=UU^\top$ for an
$n\times(n-1)$ matrix $U$ with orthonormal columns.  By the rotation invariance of
the Gaussian law, the $n-1$ rows of $Z'=U^\top Z$ are iid $N_p(0,\Sigma)$, and
$(Z')^\top Z'=Z^\top P_nZ=n\widehat\Sigma^{G}$.  Fix $t\ge0$ and set
$\delta=\sqrt{(\log p+t)/n}$.  As $n-1\ge n/2$, \cref{lem:gaussian-design} with $m=n-1$ gives,
with probability at least $1-e^{-t}$,
\[
\left|\frac{\norm{Z'v}_2}{\sqrt{n-1}}-\sqrt{v^\top\Sigma v}\right|
\le C_0\delta\norm{v}_1
\qquad\text{for all }v\in\R^p .
\]
Let $\widetilde\sigma_j=\norm{Z'_{\cdot j}}_2/\sqrt{n-1}$, which is positive almost
surely, and $Z^\circ_{\cdot j}=Z'_{\cdot j}/\widetilde\sigma_j$, so that
$\widehat R^G=(n-1)^{-1}(Z^\circ)^\top Z^\circ$.  The last display at $v=e_j$ gives
$\max_j|\widetilde\sigma_j-1|\le C_0\delta$, and
$\norm{Z^\circ_{\cdot j}-Z'_{\cdot j}}_2=\sqrt{n-1}\,|1-\widetilde\sigma_j|$.
Expanding $(Z^\circ-Z')v$ over columns, we obtain for all $v$ simultaneously
\[
\left|\sqrt{v^\top\widehat R^Gv}-\frac{\norm{Z'v}_2}{\sqrt{n-1}}\right|
\le\frac{\norm{(Z^\circ-Z')v}_2}{\sqrt{n-1}}
\le\sum_j|v_j|\,|1-\widetilde\sigma_j|
\le C_0\delta\norm{v}_1 .
\]
The triangle inequality gives the stated bound with constant $2C_0$.
\end{proof}

\begin{proof}[Proof of \cref{cor:NS-RE}]
The bound \eqref{eq:RE-transfer} is derived in \cref{sec:re-proof}.  For the
last statement, we first choose $K$ so that the right side of
\eqref{eq:RE-transfer} is at most $\eta\kappa_0$ whenever
$n\ge Ks(\log p+\log\log n)$, and then show that $n\ge As\log p$ implies this
inequality for a suitable $A=A(K)$.

Take $t=\log p$, so that $\log p+t=2\log p$ and the event of
\eqref{eq:NS-RSC-tail} has probability at least $1-C/p$.  With $C$ the constant in \eqref{eq:RE-transfer}, set
$K=2C^2(1+c_0)^2/(\eta^2\kappa_0^2)$, so that
$C(1+c_0)\sqrt{2/K}=\eta\kappa_0$.  Since
$2\log p+\log\log n\le2(\log p+\log\log n)$, the right side of
\eqref{eq:RE-transfer} is at most $\eta\kappa_0$ whenever
$n\ge Ks(\log p+\log\log n)$, and $\eta\kappa_0\le\eta\kappa_\Sigma(s,c_0)$ by the
first condition in \eqref{eq:slogp}.

Let $x=n/(s\log p)$ and suppose that $x\ge1$.  Since $s\le p$ and
$\log\log p\le\log p$, we have $\log n\le2\log p+\log x$, which is at most
$2\log p\,(1+\log x)$ because $2\log p\ge1$.  As $\log(2\log p)\le\log p$, this gives
$\log\log n\le\log p+\log(1+\log x)$, and hence
\begin{equation}
\log p+\log\log n\le2\{1+\log(1+\log x)\}\log p
\qquad\text{for }x=\frac n{s\log p}\ge1 .
\label{eq:absorb}
\end{equation}
The inequality $n\ge Ks(\log p+\log\log n)$ therefore holds once
$2K\{1+\log(1+\log x)\}\le x$.  The ratio $\{1+\log(1+\log x)\}/x$ decreases on
$[1,\infty)$, since $x$ times the derivative of its numerator is
$1/(1+\log x)$, which is at most the numerator.  It is therefore enough to choose
$A\ge1$ with $2K\{1+\log(1+\log A)\}\le A$.  Let $L=\log(e^e+K)$ and
$A=\max\{9,\,C_1K(1+\log L)\}$ for a universal $C_1\ge1$.  Since $L\ge1$ and both
$\log K$ and $\log(1+\log L)$ are at most $L$, we have
$1+\log A\le\{\log(9C_1)+3\}L$, so
$2\{1+\log(1+\log A)\}\le2+2\log\{\log(9C_1)+3\}+2\log L\le C_1(1+\log L)$ once
$C_1$ is large enough.  Multiplying by $K$ gives the condition.  With this $A$, $n\ge As\log p$ implies
$n\ge Ks(\log p+\log\log n)$, and the last statement follows.
\end{proof}

\begin{proof}[Proof of \cref{prop:maxnorm-lower}]
Under $\Sigma=I_p$ the columns of $Z$ are independent $N_n(0,I_n)$ vectors, so
\citet[Corollary~2.1 of the arXiv version]{CaiJiang2012} applies to the Pearson correlation matrix
$\widehat R^G$ and gives
$\sqrt{n/\log p}\,\norm{\widehat R^G-I_p}_{\max}\to2$ in probability as
$n,p\to\infty$ with $\log p=o(n)$.  By \cref{cor:oracle} with $t=\log p$, whose
event has probability at least $1-C/p\to1$,
\[
\sqrt{\frac{n}{\log p}}\;
\norm{\widehat\Sigma^{\NS}-\widehat R^G}_{\max}
=O_{\Pp}\!\left(\sqrt{\frac{\log p}{n}}+\frac{\log\log n}{\sqrt{n\log p}}\right)
=o_{\Pp}(1).
\]
The claim follows from the triangle inequality
\[
\bigl|\norm{\widehat\Sigma^{\NS}-I_p}_{\max}
-\norm{\widehat R^G-I_p}_{\max}\bigr|
\le\norm{\widehat\Sigma^{\NS}-\widehat R^G}_{\max} .
\]
Since the limit is positive, the error is of exact order $\sqrt{\log p/n}$, the
order in \eqref{eq:max-sharp} for $t\lesssim\log p$.
\end{proof}

\section{Proofs for the applications}
\label[appendix]{app:apps}

This appendix proves \cref{cor:regression,cor:graph} through a deterministic
error bound for $\ell_1$-penalized quadratic programs.  Each proof verifies
the two inputs of that bound on one event: the gradient condition, at a
rescaled target, through \cref{cor:oracle} and Gaussian deviation bounds for
the latent design, and the restricted eigenvalue through \cref{cor:NS-RE}.
The appendix ends with the bound $\kappa_\Sigma(s,3)\ge M^{-1/2}$ and the
comparison with the max-norm route, both stated in \cref{sec:gradient}.

\begin{lemma}[Deterministic error bound]
\label[lemma]{lem:det-lasso}
Let $H\in\R^{p\times p}$ be symmetric positive semidefinite, let $b\in\R^p$,
let $\lambda>0$, and let
\[
\widehat\theta
\in
\arg\min_{\theta\in\R^p}
\left\{
\frac12\theta^\top H\theta-b^\top\theta+\lambda\norm{\theta}_1
\right\}.
\]
Let $\theta^\star$ have support $S$ with $|S|\le s$, and suppose
\begin{equation}
\norm{H\theta^\star-b}_\infty\le\lambda/2.
\label{eq:det-score}
\end{equation}
Then $\Delta=\widehat\theta-\theta^\star\in\cC(S,3)$, and if
$\kappa_H(s,3)>0$,
\[
\norm{\Delta}_2
\le
\frac{3\sqrt s\,\lambda}{\kappa_H^2(s,3)},
\qquad
\norm{\Delta}_1
\le
\frac{12s\,\lambda}{\kappa_H^2(s,3)}.
\]
\end{lemma}

\begin{proof}
We first show that a minimizer exists under \eqref{eq:det-score}, which the
proof of \cref{cor:graph} uses, and then bound $\Delta$.  Let $Q$ denote the objective.
Expanding the quadratic term and using H\"older's inequality with
\eqref{eq:det-score}, every $u\in\R^p$ satisfies
\[
Q(\theta^\star+u)-Q(\theta^\star)
\ge
\frac12u^\top Hu-\frac\lambda2\norm{u}_1
+\lambda\bigl(\norm{\theta^\star+u}_1-\norm{\theta^\star}_1\bigr).
\]
Since $H\succeq0$ and $\norm{\theta^\star+u}_1\ge\norm{u}_1-\norm{\theta^\star}_1$,
the right side is at least
$\frac\lambda2\norm{u}_1-2\lambda\norm{\theta^\star}_1$.  Hence $Q$ is coercive and,
being continuous, attains its minimum.  At $u=\Delta$ the left side is at most
zero, so decomposability of the $\ell_1$ norm gives
\[
\frac12\Delta^\top H\Delta
\le
\frac\lambda2\norm{\Delta}_1+\lambda(\norm{\Delta_S}_1-\norm{\Delta_{S^c}}_1)
=
\frac32\lambda\norm{\Delta_S}_1
-
\frac12\lambda\norm{\Delta_{S^c}}_1.
\]
The left side is nonnegative, so
$\norm{\Delta_{S^c}}_1\le3\norm{\Delta_S}_1$.  On this cone,
$\Delta^\top H\Delta\ge\kappa_H^2(s,3)\norm{\Delta}_2^2$ and
$\norm{\Delta_S}_1\le\sqrt s\,\norm{\Delta}_2$, so
$\tfrac12\kappa_H^2(s,3)\norm{\Delta}_2^2\le\tfrac32\lambda\sqrt s\,\norm{\Delta}_2$,
which gives the first bound.  The second follows from
$\norm{\Delta}_1\le4\norm{\Delta_S}_1\le4\sqrt s\,\norm{\Delta}_2$.
\end{proof}

The proofs of \cref{cor:regression,cor:graph} compare the minimizer with a
rescaled target and verify the gradient condition there on the event of the
following lemma.  Let $Z$ denote the latent $n\times m$ data matrix of the
application, with $m=p+1$ for regression and $m=p$ for the graphical model,
let $\widehat\sigma_k=(\widehat\Sigma^G_{kk})^{1/2}$ and
$\widehat D=\operatorname{Diag}(\widehat\sigma_1,\ldots,\widehat\sigma_m)$, so
that $\widehat R^G=\widehat D^{-1}\widehat\Sigma^G\widehat D^{-1}$, and let
$r=\sqrt{\log p/n}$ and $a_n=(\log p+\log\log n)/n$.

\begin{lemma}[Events for the applications]
\label[lemma]{lem:app-events}
Let $L\le p$, let $w_1,\ldots,w_L\in\R^m$ be fixed, and let
$W_l=Zw_l$ and $\tau_l^2=w_l^\top\Sigma w_l$.  There is a universal constant
$c>0$ such that, if $\log p\le cn$, then with probability at least $1-C/p$,
\[
\norm{\widehat\Sigma^{\NS}-\widehat R^G}_{\max}\le Ca_n,
\qquad
\max_{k\le m}|\widehat\sigma_k-1|\le Cr\le\frac12,
\]
and $|n^{-1}Z_{\cdot k}^\top P_nW_l-(\Sigma w_l)_k|\le C\tau_lr$ for all
$k\le m$ and $l\le L$.
\end{lemma}

\begin{proof}[Proof of \cref{lem:app-events}]
The first bound is \cref{cor:oracle} with $t=\log p$, since
$\log m\le2\log p$.  For the others, let $Z^+$ be the matrix with columns
$Z_{\cdot1},\ldots,Z_{\cdot m}$ and $W_l/\tau_l$ for the $l$ with
$\tau_l>0$.  Its rows are iid centered Gaussian vectors with unit
variances, and it has at most $m+p$ columns, with $\log(m+p)\le3\log p$.
Since $\log(m+p)+\log p\le4cn$, the proof of \cref{lem:oracle-expansion}
applies to $Z^+$ with $t=\log p$ once $c$ is small.  Its first step bounds the
max norm of $n^{-1}(Z^+)^\top P_nZ^+$ minus the covariance matrix of a row by
$Cr$ with probability at least $1-C/p$.  The intersection of this event with that of \cref{cor:oracle} has
probability at least $1-C/p$.  The diagonal
entries give $|\widehat\sigma_k-1|\le|\widehat\sigma_k^2-1|\le Cr$, which is
at most $1/2$ once $c$ is small.  The entry in row $k$ and in the column of
$W_l/\tau_l$ is $n^{-1}Z_{\cdot k}^\top P_nW_l/\tau_l$, with population
value $(\Sigma w_l)_k/\tau_l$; multiplying by $\tau_l$ gives the last
bound.  If $\tau_l=0$, then $W_l=0$ almost surely and
$(\Sigma w_l)_k=\operatorname{Cov}(Z_{1k},W_{1l})=0$.
\end{proof}

We now choose the constant $A$ of \cref{cor:regression,cor:graph} so that
$\sqrt s\,a_n\le\kappa_0r$; their proofs use this inequality to pass from
$\widehat R^G$ to $\widehat\Sigma^{\NS}$.  Let
$x=n/(s\log p)$.  By \eqref{eq:absorb}, for $x\ge1$ the ratio
$\sqrt s\,a_n/r=(1+\log\log n/\log p)/\sqrt x$ is at most
$2\{1+\log(1+\log x)\}/\sqrt x$, which tends to zero as $x\to\infty$.  Hence, for a
constant $A\ge1$ that depends only on $\kappa_0$,
\begin{equation}
\sqrt s\,a_n\le\kappa_0r
\qquad\text{whenever }n\ge A\,s\log p.
\label{eq:transfer}
\end{equation}
  In both
corollaries, $A$ is also taken at least $1/c$, with $c$ from
\cref{lem:app-events}, and at least the constant of \cref{cor:NS-RE} for
$c_0=3$ and $\eta=1/2$.  Testing a coordinate vector shows that the
restricted eigenvalues of a correlation matrix are at most one, so
$\kappa_0\le1$ in both corollaries.

\begin{proof}[Proof of \cref{cor:regression}]
We first bound the noise variance of the latent regression and the norms of
$\beta^\star$.  We then bound the loss gradient at a rescaled target
$\beta^\circ$, first with $\widehat R^G$ and then with $\widehat\Sigma^{\NS}$,
apply \cref{lem:det-lasso} there, and return to $\beta^\star$.  The notation is
that introduced before \cref{lem:app-events}.  Write $Z_{\cdot Y}$ for the column of latent responses and
$Z_{\cdot X}$ for the $n\times p$ block of latent covariates, and let
$\varepsilon=Z_{\cdot Y}-Z_{\cdot X}\beta^\star$.  Since
$\Sigma_{XX}\beta^\star=\Sigma_{XY}$, each entry of $\varepsilon$ is
uncorrelated with the covariates in its row, and its variance
$\tau^2=1-(\beta^\star)^\top\Sigma_{XX}\beta^\star$ is at most one.  Since
$\tau^2\ge0$, this quadratic form is also at most one, and the
restricted-eigenvalue condition for the $s$-sparse $\beta^\star$ gives $\norm{\beta^\star}_2\le\kappa_0^{-1}$, hence
$\norm{\beta^\star}_1\le\sqrt s/\kappa_0$.

Apply \cref{lem:app-events} with $m=p+1$ and the single vector $w$ with
$Zw=\varepsilon$, so that $(\Sigma w)_k=0$ for every covariate $k$.  The
covariates follow \eqref{eq:model} with correlation matrix $\Sigma_{XX}$, and
their normal-score matrix is $\widehat\Sigma^{\NS}_{XX}$, so \cref{cor:NS-RE}
applies to them with $c_0=3$ and $\eta=1/2$.  The intersection of the two
events has probability at least $1-C/p$, and on it $\kappa_{\widehat\Sigma^{\NS}_{XX}}(s,3)\ge\kappa_0/2$.  Let
$\widehat D_X$ be the covariate block of $\widehat D$ and $\widehat\sigma_Y$
its response entry, and let $\beta^\circ=\widehat D_X\beta^\star/\widehat\sigma_Y$,
which has the support of $\beta^\star$.  Since
$\widehat R^G=\widehat D^{-1}\widehat\Sigma^G\widehat D^{-1}$,
\[
\widehat R^G_{XX}\beta^\circ-\widehat R^G_{XY}
=\frac{\widehat D_X^{-1}(\widehat\Sigma^G_{XX}\beta^\star-\widehat\Sigma^G_{XY})}{\widehat\sigma_Y}
=-\frac{\widehat D_X^{-1}Z_{\cdot X}^\top P_n\varepsilon}{n\,\widehat\sigma_Y},
\]
whose entries are at most $4C\tau r\le4Cr$ in absolute value by
\cref{lem:app-events}, with $C$ the constant of that lemma, since $\tau\le1$ and every $\widehat\sigma_k\ge1/2$.  Replacing $\widehat R^G$ by $\widehat\Sigma^{\NS}$
changes this vector by at most
$\norm{\widehat\Sigma^{\NS}-\widehat R^G}_{\max}(1+\norm{\beta^\circ}_1)$ in
$\ell_\infty$ norm.  The first factor is at most $Ca_n$ by the
same lemma.  As
$\norm{\beta^\circ}_1\le3\norm{\beta^\star}_1\le3\sqrt s/\kappa_0$ and
$1\le\sqrt s/\kappa_0$, the change is at most
$4Ca_n\sqrt s/\kappa_0\le4Cr$ by \eqref{eq:transfer}.  Hence
$\norm{\widehat\Sigma^{\NS}_{XX}\beta^\circ-\widehat\Sigma^{\NS}_{XY}}_\infty\le8Cr\le\lambda/2$
when $C_\lambda\ge16C$, and \cref{lem:det-lasso} with
$H=\widehat\Sigma^{\NS}_{XX}$, $b=\widehat\Sigma^{\NS}_{XY}$ and
$\theta^\star=\beta^\circ$ gives
$\norm{\widehat\beta-\beta^\circ}_2\le12C_\lambda\sqrt s\,r/\kappa_0^2$ and
$\norm{\widehat\beta-\beta^\circ}_1\le48C_\lambda s\,r/\kappa_0^2$.  Finally,
$|\widehat\sigma_k/\widehat\sigma_Y-1|\le2|\widehat\sigma_k-\widehat\sigma_Y|\le4Cr$,
so $\norm{\beta^\circ-\beta^\star}_q\le4Cr\norm{\beta^\star}_q$ for $q=1,2$,
which is at most $4Cr\sqrt s/\kappa_0$ and $4Cr/\kappa_0$, respectively.  The
triangle inequality gives \eqref{eq:reg-rates}.
\end{proof}

The restricted-eigenvalue condition also makes $\beta^\star$ the unique
$s$-sparse solution of the normal equations.  The difference $h$ of two such
solutions is $2s$-sparse and lies in $\cC(S,1)$ for $S$ the set of its $s$
largest coordinates in absolute value.  It satisfies $h^\top\Sigma_{XX}h=0$,
which $\kappa_{\Sigma_{XX}}(s,3)\ge\kappa_0>0$ rules out unless $h=0$.

\begin{figure}[t]
\centering
\includegraphics[width=\textwidth]{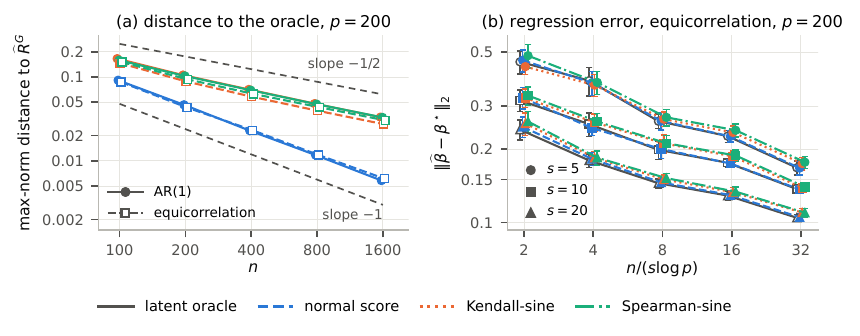}
\caption{(a) Mean max-norm distance to the latent oracle $\widehat R^G$
against $n$, for $p=200$, with $50$ replicates per point; the dashed lines
without markers have slopes $-1$ and $-1/2$.  (b) Mean $\ell_2$ error of the regression
estimate against $n/(s\log p)$, for the equicorrelation design under
five-fold cross-validation, with $30$ replicates per point.  Error bars show
$\pm2$ standard errors.}
\label{fig:sims}
\end{figure}

\begin{proof}[Proof of \cref{cor:graph}]
The steps are those of the proof of \cref{cor:regression}, carried out for all
$p$ columns on one event.
For each $j$, $\theta^\star_j$ is $s$-sparse and
$\Sigma\theta^\star_j=e_j$, so the restricted-eigenvalue condition gives
$\kappa_0^2\norm{\theta^\star_j}_2^2\le(\theta^\star_j)^\top\Sigma\theta^\star_j
=\Theta^\star_{jj}\le\norm{\theta^\star_j}_2$.  Hence
$\norm{\theta^\star_j}_2\le\kappa_0^{-2}$,
$\norm{\theta^\star_j}_1\le\sqrt s/\kappa_0^2$, and the entries of
$Z\theta^\star_j$ have variance $\Theta^\star_{jj}\le\kappa_0^{-2}$.  Apply
\cref{lem:app-events} with $m=L=p$ and $w_l=\theta^\star_l$, and intersect its
event with that of \cref{cor:NS-RE} for $c_0=3$ and $\eta=1/2$; the
intersection has probability at least $1-C/p$, and on it
$\kappa_{\widehat\Sigma^{\NS}}(s,3)\ge\kappa_0/2$.  Let
$\theta^\circ_j=\widehat\sigma_j\widehat D\theta^\star_j$, which has the
support of $\theta^\star_j$.  Since $\widehat\sigma_j\widehat D^{-1}e_j=e_j$
and $\Sigma\theta^\star_j=e_j$,
\[
\widehat R^G\theta^\circ_j-e_j
=\widehat\sigma_j\widehat D^{-1}(\widehat\Sigma^G-\Sigma)\theta^\star_j ,
\]
whose $k$th entry is
$(\widehat\sigma_j/\widehat\sigma_k)\{n^{-1}Z_{\cdot k}^\top P_nZ\theta^\star_j-(\Sigma\theta^\star_j)_k\}$.
By \cref{lem:app-events}, with $C$ the constant of that lemma, and
$\Theta^\star_{jj}\le\kappa_0^{-2}$, this entry is at most $3C\kappa_0^{-1}r$ in absolute value, simultaneously in $j$ and $k$.
By the same lemma and
$\norm{\theta^\circ_j}_1\le3\norm{\theta^\star_j}_1\le3\sqrt s/\kappa_0^2$,
replacing $\widehat R^G$ by $\widehat\Sigma^{\NS}$ changes this vector by at
most $3Ca_n\sqrt s/\kappa_0^2\le3C\kappa_0^{-1}r$ in $\ell_\infty$ norm; the
second inequality uses \eqref{eq:transfer}.  Hence the gradient condition \eqref{eq:det-score}
holds at $\theta^\circ_j$ for all $j$ when $C_\lambda\ge12C$, so a minimizer
exists by the first part of the proof of \cref{lem:det-lasso}, and the lemma gives
$\norm{\widehat\theta_j-\theta^\circ_j}_2\le12C_\lambda\sqrt s\,r/\kappa_0^3$
and $\norm{\widehat\theta_j-\theta^\circ_j}_1\le48C_\lambda s\,r/\kappa_0^3$.
Finally, $|\widehat\sigma_j\widehat\sigma_k-1|\le3Cr$, so
$\norm{\theta^\circ_j-\theta^\star_j}_q\le3Cr\norm{\theta^\star_j}_q$, which is
at most $3Cr\sqrt s/\kappa_0^2$ for $q=1$ and $3Cr/\kappa_0^2$ for $q=2$.
The triangle inequality gives \eqref{eq:graph-rates}, and summing the
squared $\ell_2$ bounds over columns gives the Frobenius bound.
\end{proof}

Finally, we compare \eqref{eq:graph-rates} with the max-norm route of
\cref{sec:gradient} under a bound $M\ge\max_j\norm{\theta^\star_j}_1$.  That
route bounds the gradient
$\widehat\Sigma^{\NS}\theta^\star_j-e_j=(\widehat\Sigma^{\NS}-\Sigma)\theta^\star_j$
by $M\norm{\widehat\Sigma^{\NS}-\Sigma}_{\max}$ in $\ell_\infty$ norm.  By
\cref{thm:maxnorm} with $t=\log p$, it therefore takes $\lambda$ of order
$M\sqrt{\log p/n}$, and \cref{lem:det-lasso} with
$\kappa_{\widehat\Sigma^{\NS}}(s,3)\ge\kappa_0/2$ gives the rate
$M\kappa_0^{-2}\sqrt{s\log p/n}$.  The comparison uses two facts.  First,
$\lambda_{\max}(\Theta^\star)\le M$, because the spectral norm of a symmetric matrix is at most its largest column
$\ell_1$ norm, and hence $\kappa_\Sigma(s,3)\ge\lambda_{\min}(\Sigma)^{1/2}\ge
M^{-1/2}$.  Second, $M\ge\Theta^\star_{jj}\ge1/\Sigma_{jj}=1$ by the
Cauchy--Schwarz inequality.  \Cref{cor:graph} applied with
$\kappa_0'=\max\{\kappa_0,M^{-1/2}\}$ in place of $\kappa_0$ therefore gives
the factor $(\kappa_0')^{-3}\le M^{1/2}\kappa_0^{-2}\le M\kappa_0^{-2}$ in
\eqref{eq:graph-rates}; the sample-size condition for $\kappa_0'$ follows from
that for $\kappa_0$, since $A$ can be taken nonincreasing in $\kappa_0$: a larger $\kappa_0$ only
relaxes \eqref{eq:transfer} and decreases $K$ in the proof of \cref{cor:NS-RE}.

\section{Simulations}
\label[appendix]{app:sims}

Two experiments illustrate \cref{cor:oracle} and \cref{cor:regression}.
From each latent sample, both compute four matrices: the latent oracle
$\widehat R^G$, the normal-score matrix $\widehat\Sigma^{\NS}$, and the
sine-transformed Kendall and Spearman matrices.  The comparisons are therefore
paired.  The Kendall and Spearman matrices have entries
$\sin(\pi\widehat\tau_{jk}/2)$ and $2\sin(\pi\widehat\rho_{jk}/6)$, where
$\widehat\tau_{jk}$ and $\widehat\rho_{jk}$ are the sample Kendall and Spearman
rank correlations \citep{LiuHanYuanLaffertyWasserman2012}.  The latent correlation matrix (the covariate block in the
regression experiment) is the AR(1) matrix with entries $0.5^{|j-k|}$ or the
equicorrelation matrix $0.5I_p+0.5\one\one^\top$.  The rank-based matrices
do not depend on the marginal transformations, so none are applied.

\paragraph{Oracle approximation.}
The first experiment draws $50$ latent samples for each design, each
$p\in\{50,200\}$ and each $n\in\{100,200,400,800,1600\}$.  As $n$ grows
sixteenfold, the mean of $\norm{\widehat\Sigma^{\NS}-\widehat R^G}_{\max}$
falls by a factor of $14$ to $16$.  Its product
with $n/(\log p+\log\log n)$ stays between $1.17$ and $1.27$ for $p=50$ and
between $1.24$ and $1.35$ for $p=200$, in agreement with \cref{cor:oracle}.
The Kendall and Spearman distances fall by a factor of $4.4$ to $5.3$, and at
$n=1600$ they are $4.5$ to $6.2$ times the normal-score distance
(Figure~\ref{fig:sims}(a) for $p=200$).
With respect to $\Sigma$, the mean max-norm error of $\widehat\Sigma^{\NS}$
exceeds the oracle's by at most $3.1\%$, and by more than $1.4\%$ only for
equicorrelation at $n=100$.  The Kendall and Spearman errors exceed the
oracle's by $3.3\%$ to $11.5\%$.

\begin{figure}[t]
\centering
\includegraphics[width=\textwidth]{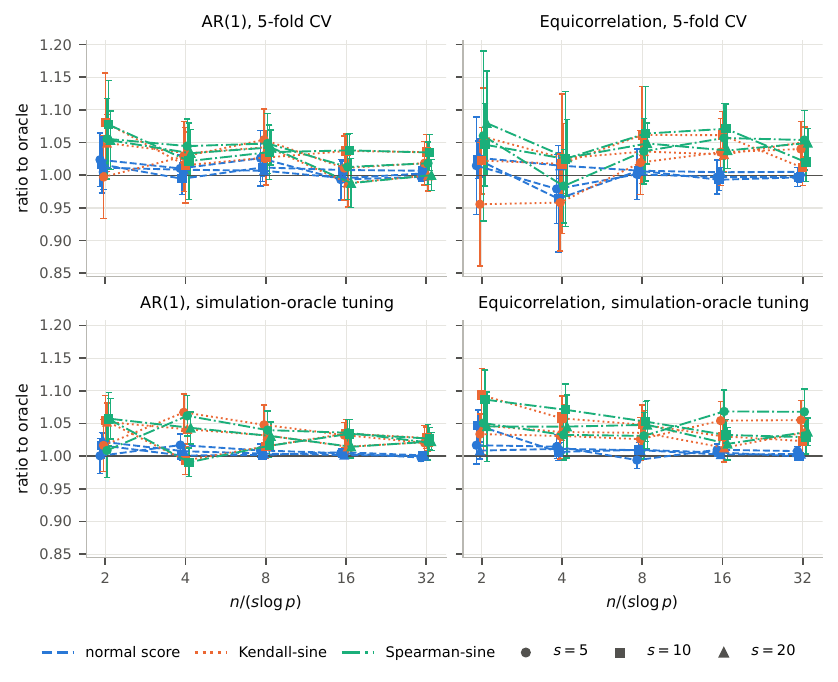}
\caption{Mean $\ell_2$ error of the regression estimate from
each rank-based matrix, divided by that of the latent oracle, against
$n/(s\log p)$; $p=200$, $30$ replicates per point, error bars of $\pm2$ paired
standard errors.  Top: five-fold cross-validation.  Bottom:
simulation-oracle tuning, which uses the true $\beta^\star$.}
\label{fig:ratios}
\end{figure}

\paragraph{Regression: design.}
The second experiment compares the regression estimates of
\cref{sec:regression} computed from the four matrices.  The covariate block
$\Sigma_{XX}$ is one of the two designs, with
$p=200$.  For $s\in\{5,10,20\}$ the target
$\beta^\star$ has first coefficient $0.4$, $s-1$ other coefficients
$0.4/(s-1)$ and $p-s$ zeros, so that $\norm{\beta^\star}_1=0.8$ and
$\norm{\beta^\star}_2\ge0.4$.  For the equicorrelation matrix the support is
$\{1,\ldots,s\}$; for the AR(1) matrix it is
$\{1+k\lfloor p/s\rfloor:0\le k<s\}$.  The latent response is
$(\beta^\star)^\top Z_X+\varepsilon$, where $Z_X$ is the latent covariate
vector and $\varepsilon$ is Gaussian, independent of $Z_X$, with variance
$1-(\beta^\star)^\top\Sigma_{XX}\beta^\star$, so the response has unit
variance.  The sample size is $n=c\,s\log p$, rounded, with
$c\in\{2,4,8,16,32\}$, and each of the $30$ cells has $30$ replicates.

\paragraph{Regression: estimators and tuning.}
Each matrix gives the program of \cref{sec:regression} with
$\lambda=c_\lambda\sqrt{\log p/n}$, solved by accelerated proximal gradient
descent along a decreasing path of $20$ log-spaced values of $c_\lambda$
from $13.3$ to $0.011$.  The Kendall and Spearman matrices need not be
positive semidefinite, so the eigenvalues of their
covariate blocks below $10^{-3}$ are raised to $10^{-3}$.  Two rules choose $c_\lambda$.
Simulation-oracle tuning selects, on each method's own path, the value of
$c_\lambda$ that minimizes $\norm{\widehat\beta-\beta^\star}_2$.  Five-fold cross-validation selects the value that
minimizes the quadratic loss of \cref{sec:regression}, averaged over the five
folds.
For each fold, the loss uses the same method's matrix computed from the
held-out fold, at the estimate fitted on the other four folds.  Each matrix is
computed from its own subsample alone, the rank-based ones from the ranks
within that subsample, and the eigenvalues of the Kendall and Spearman blocks
are raised as above.  The fit on four folds uses
$\lambda=c_\lambda\sqrt{\log p/n'}$, with $n'$ their number of observations,
and the reported estimate is the full-sample fit at the chosen $c_\lambda$.

\paragraph{Regression: results.}
The sample sizes are multiples of $s\log p$, the order that
\cref{cor:regression} requires.  In every cell and under both tuning rules, the
mean $\ell_2$ error of the normal-score estimate exceeds the oracle's by at
most $5\%$; for the Kendall and Spearman estimates the excess is up to $9\%$.
Figure~\ref{fig:sims}(b) shows the mean $\ell_2$ errors for the
equicorrelation design under cross-validation.  \Cref{fig:ratios} shows,
for each rank-based matrix, the mean $\ell_2$ error
divided by that of the oracle; the standard errors of these ratios are
computed by the delta method from the paired replicates.  Over both designs, all $s$ and
both tuning rules, the oracle's mean $\ell_2$ error lies in $[0.20,0.46]$ at
$n/(s\log p)=2$ and in $[0.09,0.17]$ at $n/(s\log p)=32$; for comparison, the
error $\norm{\beta^\star}_2$ of the zero estimate lies in $[0.41,0.45]$.  The normal-score ratios lie in $[0.96,1.03]$ under
cross-validation and in $[0.99,1.05]$ under simulation-oracle tuning, and
exceed one by more than two standard errors in $1$ and $11$ of the $30$
cells.  The Kendall and Spearman ratios lie in $[0.96,1.08]$ under
cross-validation and in $[0.99,1.09]$ under simulation-oracle tuning, and
exceed one by that margin in $24$ and $40$ of their $60$ cells.  No ratio of any method is below one by more than two standard
errors.  The selected estimate is zero in some replicates of the six cells
with $n\le106$, and in no other cell.  This happens for the oracle as well as
for the rank-based matrices: in up to $43\%$ of the replicates under
simulation-oracle tuning, and in up to $30\%$ under cross-validation, where
it occurs only for the AR(1) design.

\end{document}